\documentclass[ba]{imsart}

\RequirePackage[T1]{fontenc}
\RequirePackage[utf8]{inputenc}
\RequirePackage{amsthm,amsmath,amsfonts,amssymb,mathtools}
\RequirePackage[authoryear]{natbib}
\RequirePackage{booktabs}
\RequirePackage{float}
\RequirePackage{graphicx}
\RequirePackage{enumitem}
\RequirePackage[ruled,vlined,linesnumbered]{algorithm2e}
\RequirePackage{aliascnt}
\RequirePackage[colorlinks,citecolor=blue,urlcolor=blue]{hyperref}
\RequirePackage[capitalise,nameinlink]{cleveref}

\pubyear{2026}
\volume{TBA}
\issue{TBA}
\firstpage{1}
\lastpage{1}

\startlocaldefs
\setlist{itemsep=2pt,topsep=4pt}
\numberwithin{equation}{section}

\newcommand{\sharedtheorem}[3]{%
  \newaliascnt{#1}{theorem}%
  \newtheorem{#1}[#1]{#2}%
  \aliascntresetthe{#1}%
  \crefname{#1}{#2}{#3}%
  \Crefname{#1}{#2}{#3}}
\theoremstyle{plain}
\newtheorem{theorem}{Theorem}[section]
\sharedtheorem{lemma}{Lemma}{Lemmas}
\sharedtheorem{proposition}{Proposition}{Propositions}
\sharedtheorem{corollary}{Corollary}{Corollaries}
\sharedtheorem{conjecture}{Conjecture}{Conjectures}
\theoremstyle{definition}
\sharedtheorem{definition}{Definition}{Definitions}
\sharedtheorem{example}{Example}{Examples}
\newtheorem*{assumptionF}{Assumption (F)}
\newtheorem*{assumptionP}{Assumption (P)}
\newtheorem*{assumptionL}{Assumption (L)}
\theoremstyle{remark}
\sharedtheorem{remark}{Remark}{Remarks}

\crefname{algocf}{Algorithm}{Algorithms}
\Crefname{algocf}{Algorithm}{Algorithms}

\newcommand{\R}{\mathbb{R}}
\newcommand{\E}{\mathbb{E}}
\newcommand{\Rp}{\mathbb{R}_{+}}
\newcommand{\T}{\top}
\newcommand{\given}{\mid}
\newcommand{\post}{\Pi}
\newcommand{\dd}{\mathrm{d}}
\newcommand{\cost}{\gamma}
\DeclareMathOperator{\supp}{supp}
\DeclareMathOperator{\spn}{span}
\DeclareMathOperator{\cone}{cone}

\DeclareMathOperator{\rank}{rank}
\DeclareMathOperator{\conv}{conv}

\DeclarePairedDelimiter{\abs}{\lvert}{\rvert}
\DeclarePairedDelimiter{\norm}{\lVert}{\rVert}

\endlocaldefs

\begin{document}

\begin{frontmatter}
\title{Posterior Tail Indices and the Existence of Posterior Moments in Binary Regression under Separation}
\runtitle{Posterior moments under separation}

\begin{aug}
\author[A]{\fnms{Oktay}~\snm{Karaku\c{s}}\ead[label=e1]{karakuso@cardiff.ac.uk}}
\and
\author[B]{\fnms{Can}~\snm{Ey\"upo\u{g}lu}\ead[label=e2]{eyupogluc@cardiff.ac.uk}}
\address[A]{Department of Computer Science and Informatics, Cardiff University\printead[presep={,\ }]{e1}}
\address[B]{Department of Computer Science and Informatics, Cardiff University, and Department of Computer Engineering, Turkish Air Force Academy, National Defence University\printead[presep={,\ }]{e2}}
\runauthor{O. Karaku\c{s} and C. Ey\"upo\u{g}lu}
\end{aug}

\begin{abstract}
Under complete or quasi-complete separation, the likelihood of a binary regression model fails to decay along a polyhedral cone of coefficient directions, and the posterior tails are inherited from the prior. With independent heavy-tailed priors, such as Cauchy and Student-$t$ defaults, the posterior is proper, yet posterior means, variances and Monte Carlo standard errors may not exist. Existing results characterise only the posterior mean. For the logit, probit and other light-tailed links, and independent priors with coordinate-specific polynomial tail indices, we determine the posterior tail index of every linear functional of the coefficients. Each one-sided index is the smallest cost of a coordinate section of the separation cone along which the functional increases: the sum of the prior density exponents of its coordinates minus its dimension. Posterior tail probabilities obey matching power bounds up to logarithmic factors, and an absolute posterior moment is finite if and only if its order is smaller than both one-sided indices. The criterion contains the solitary-separator criterion for posterior means under independent Cauchy priors, covers light-tailed priors on selected coefficients, and is computable by linear programming before posterior simulation. The SPECT heart training data illustrate the role of coordinate sections and predictor coding.

\end{abstract}



\end{frontmatter}

\section{Introduction}\label{sec:intro}

Separation is a familiar obstacle in binary regression. When a linear combination of the predictors perfectly or quasi-perfectly divides the successes from the failures, the maximum likelihood estimate does not exist \citep{AlbertAnderson1984,SantnerDuffy1986}, and the likelihood remains bounded away from zero as the coefficients diverge along a cone of directions. Penalised likelihood methods \citep{Firth1993,HeinzeSchemper2002,KosmidisFirth2021} and weakly informative priors \citep{Gelman2008} were developed in part to restore finite and stable estimates in this situation. In the Bayesian formulation, any proper prior gives a proper posterior, because the likelihood of a binary regression model is bounded by one. Propriety, however, says nothing about the summaries that are routinely reported: posterior means, standard deviations, and Monte Carlo standard errors all presuppose the existence of posterior moments, and under separation these moments are governed by the tails of the prior in the separating directions.

The issue is sharpest for heavy-tailed priors. Independent Cauchy priors, with scale $10$ for the intercept and $2.5$ for the other coefficients, were proposed by \citet{Gelman2008} as a default for logistic regression, and Student-$t$ priors are a common alternative. \citet{GhoshLiMitra2018} showed that, under independent Cauchy priors, the posterior mean of a coefficient $\beta_j$ exists if and only if the corresponding predictor is not a \emph{solitary separator}, that is, unless the hyperplane $\{x_j=0\}$ by itself separates the data. They also showed that posterior means need not exist under a multivariate Cauchy prior, and reported very slowly converging running means and slowly decaying autocorrelations in Markov chain Monte Carlo output under Cauchy priors. They remarked that they had not verified the existence of second or higher posterior moments under Cauchy priors \citep[Section~4]{GhoshLiMitra2018}; see also the review of \citet{Ghosh2019}. \citet{PhamPham2021} studied necessary and sufficient conditions for the existence of the posterior mean in logistic regression for a broader class of priors, and \citet{Astutik2025} obtained a first-moment criterion of the solitary-separator type for a binomial dissimilarity model. All of these results concern the first moment. Which posterior moments exist beyond the first, and at what rate the posterior tails decay, has to our knowledge remained open, although it is these properties that decide whether posterior standard deviations and Monte Carlo standard errors are meaningful.

This paper answers that question for independent priors with polynomial tails, by describing how the geometry of separation interacts with the tails of the prior. Let $z_i=(2y_i-1)x_i$ be the signed design vectors and $K=\{\beta:z_i^\T\beta\ge 0,\ i=1,\dots,n\}$ the separation cone, which is nontrivial exactly when the data are completely or quasi-completely separated or the design is rank deficient. Suppose that the prior density of $\beta_i$ decays like $\abs{t}^{-(1+a_i)}$, so that $a_i$ is the prior tail index of $\beta_i$. For a linear functional $\ell^\T\beta$ we show that the posterior upper tail index is
\begin{equation}\label{eq:intro-kappa}
\kappa^+(\ell)=\min\Bigl\{\sum_{i\in S}(1+a_i)-\dim(K\cap\R^S)\ :\ S\subseteq\{1,\dots,d\},\ \ell^\T v>0\ \text{for some } v\in K\cap\R^S\Bigr\},
\end{equation}
where $\R^S$ is the coordinate subspace spanned by the predictors in $S$. More precisely, we prove that $c\,t^{-\kappa^+(\ell)}\le\post(\ell^\T\beta>t\given y)\le C\,t^{-\kappa^+(\ell)}(\log t)^{d-1}$ for all $t\ge 2$, and that the lower tail obeys the same bounds with $\kappa^+(-\ell)$. Consequently the absolute posterior moment of order $m$ of $\ell^\T\beta$ is finite if and only if $m<\kappa(\ell)=\min\{\kappa^+(\ell),\kappa^+(-\ell)\}$; in particular, when $\kappa(\ell)$ is finite the moment of the critical order $m=\kappa(\ell)$ is itself infinite (\cref{thm:main}). The result holds for every link whose tails decay faster than any power, which includes the logit, probit and complementary log-log links, and for arbitrary, coordinate-specific prior indices. Coordinates with light-tailed priors, such as a Gaussian prior on the intercept, are incorporated by setting their index to infinity (\cref{thm:light}).

The quantity in \eqref{eq:intro-kappa} has a transparent interpretation. Making all coefficients in $S$ large simultaneously costs $\sum_{i\in S}(1+a_i)$ powers of $t$ in prior density, while the likelihood leaves $\dim(K\cap\R^S)$ of these directions free and so returns that many powers of $t$ in volume. The posterior tail index is the cheapest such trade-off. The governing geometric objects are therefore the coordinate sections $K\cap\R^S$ of the separation cone, rather than the cone itself, its faces, or its extreme rays. The dimension of $K$ alone cannot determine the index, because an independent prior charges separately for every coefficient that is made large: a separating direction that involves few coefficients is cheap and one that involves many is expensive, whatever the dimension of the cone that contains them. The section $K\cap\R^S$ collects the separating directions that are available when only the coefficients in $S$ are large, and its dimension, which can be smaller than $\abs{S}$, counts the degrees of freedom regained. For Cauchy priors the cost of a set $S$ is $\abs{S}$ plus the codimension of $K\cap\R^S$ in $\R^S$. The posterior mean of $\beta_j$ is therefore lost only when a single predictor escapes, which recovers the theorem of \citet{GhoshLiMitra2018}. The posterior variance is lost already when a \emph{pair} of predictors including $X_j$ separates the data with a two-dimensional cone of coefficients (\cref{cor:cauchy}). In particular, if an intercept and one predictor completely separate the data, the posterior variances of both coefficients are infinite under Cauchy priors, wherever the separating threshold lies (\cref{prop:oneway}). Under Student-$t_{\nu_i}$ priors, all moments of $\beta_j$ of order less than $\nu_j$ always exist, and the threshold beyond is determined exactly (\cref{cor:student}). Logarithmic corrections to the power law are not an artefact of the proof: they can occur when two nested coordinate sets attain the minimum in \eqref{eq:intro-kappa} (\cref{prop:logfactor}). Several of these effects appear together in the SPECT heart data used by \citet{GhoshLiMitra2018}, which we analyse in \cref{sec:spect}.

The analysis rests on two ingredients. The first is a reduction from the likelihood to the cone: the parameter space is decomposed into finitely many simplicial cones on which the coefficients and the signed linear predictors have constant signs, and on each of them the likelihood is bounded below along the generators that lie in $K$ and decays faster than any power along the others. The second is a power-counting argument for integrals of products of powers of $1+\max_{k\in T}\lambda_k$ over an orthant, to which the prior density reduces on each simplicial cone. The convergence part of this orthant criterion is not new. After an elementary comparison between maxima and sums, it follows from the convergence theorem for Euler--Mellin integrals of \citet[Theorem~1.6]{MatsubaraHeoMizeraTelen2023}, which sharpens the sufficient conditions of \citet{NilssonPassare2013} and \citet{BerkeschForsgardPassare2014}, and the sector-decomposition argument that proves it goes back to \citet{Hepp1966}; closely related power-counting theorems are due to \citet{Weinberg1960}, \citet{HahnZimmermann1968}, \citet{TerrinTaqqu1991} and \citet{Panzer2023}. We include a short self-contained proof (\cref{lem:orthant}) because we need a tail version of the criterion. What is inherited from this literature is thus the power-counting technique. The contribution of the paper is statistical: the identification of the coordinate sections of the separation cone as the governing geometry, the reduction from the likelihood to the cone, the two-sided tail bounds, and the resulting characterisation of posterior moments. To our knowledge, neither the existence of posterior moments of arbitrary order nor the posterior tail indices had previously been characterised for this class of priors.

Related work on the Bayesian side has concentrated on propriety and on the first moment. \citet{ChenShao2001} and \citet{SpeckmanLeeSun2009} gave conditions for propriety under improper priors, \citet{ChenIbrahimKim2008} showed that, for full-rank designs, the Jeffreys prior in binomial regression is proper and has a moment generating function, from which it follows, the likelihood being bounded, that all posterior moments exist, and \citet{Rainey2016} showed that, under quasi-complete separation by a single binary predictor, the posterior of its coefficient has tails proportional to those of the prior in the separating direction. In linear regression with heavy-tailed error distributions, \citet{FernandezSteel1999,FernandezSteel2000} showed that, under standard noninformative priors, the existence of the posterior and of its moments depends on the particular sample and on the mixing distribution. In the present problem the heavy tails come from the prior, and the likelihood is flat in a cone rather than in a subspace; it is this difference that produces coordinate sections and logarithmic corrections.

The paper is organised as follows. \Cref{sec:setting} introduces the model, the assumptions and the geometry of the separation cone. \Cref{sec:main} states the main theorem, its extension to light-tailed coordinates, and the consequences for individual coefficients under Cauchy and Student-$t$ priors. \Cref{sec:proofs} contains the proofs. \Cref{sec:examples} works through examples that exhibit finite means with infinite variances, the effect of the intercept prior and of centring, and logarithmic corrections, and discusses the consequences for posterior summaries and Monte Carlo error. \Cref{sec:computation} formulates the criterion as a finite family of linear programmes, illustrates the results numerically, and applies them to the SPECT heart data. \Cref{sec:discussion} discusses the scope of the assumptions and open problems.

\paragraph{Notation.}
We write $[d]=\{1,\dots,d\}$, $\Rp=[0,\infty)$, and $\abs{S}$ for the cardinality of a finite set $S$. For $S\subseteq[d]$, $\R^S=\{\beta\in\R^d:\beta_i=0\ \text{for } i\notin S\}$. The support of a set $A\subseteq\R^d$ is $\supp A=\{i\in[d]:v_i\ne 0\ \text{for some}\ v\in A\}$, and $\supp\ell=\{i:\ell_i\neq0\}$ for a vector $\ell$. The dimension of a convex cone is the dimension of its linear span. $\norm{\cdot}$ is the Euclidean norm, $B_V(v,r)$ is the closed Euclidean ball of radius $r$ about $v$ within a linear subspace $V$, and $V^\perp$ is the orthogonal complement of $V$ in $\R^d$. For real $u$, $u_+=\max(u,0)$ and $u_-=\max(-u,0)$. We write $\sigma(u)=e^u/(1+e^u)$ for the logistic function and $\varphi(u)=\{\pi(1+u^2)\}^{-1}$ for the standard Cauchy density. Constants $c,C,B,\dots$ may change from line to line and never depend on the tail variable $t$.

\section{Model, assumptions and separation geometry}\label{sec:setting}

\subsection{Binary regression and the link condition}

We observe $(x_i,y_i)$, $i=1,\dots,n$, with $x_i\in\R^d$ and $y_i\in\{0,1\}$, and model $\Pr(y_i=1\given\beta)=F(x_i^\T\beta)$ for a distribution function $F$. An intercept, if present, is one of the coordinates of $x_i$ and receives no special treatment. Define the signed design vectors $z_i=(2y_i-1)x_i$. Then the likelihood can be written as
\begin{equation}\label{eq:likelihood}
L(\beta)=\prod_{i=1}^n F(x_i^\T\beta)^{y_i}\{1-F(x_i^\T\beta)\}^{1-y_i}=\prod_{i=1}^n G_i(z_i^\T\beta),
\end{equation}
where $G_i=F$ if $y_i=1$ and $G_i(u)=1-F(-u)$ if $y_i=0$. For links with $F(-u)=1-F(u)$, such as the logit and probit, $G_i=F$ for every $i$.

\begin{assumptionF}
Each $G_i:\R\to(0,1]$ is nondecreasing, and for every $M>0$ there is $C_M<\infty$ such that $G_i(u)\le C_M(1+\abs{u})^{-M}$ for all $u\le 0$ and all $i$.
\end{assumptionF}

In terms of $F$, (F) requires that $0<F<1$ and that both $F(u)$ as $u\to-\infty$ and $1-F(u)$ as $u\to+\infty$ decay faster than any power of $\abs{u}$. It holds for the logit link, since $\sigma(u)\le e^{u}$, for the probit link, and for the complementary log-log and log-log links. It fails for the Cauchit link and for Student-$t$ (robit) links, whose tails are polynomial; \cref{ex:cauchit} shows that the conclusions below can then fail.

\subsection{Prior assumptions}

The coefficients are a priori independent, $\pi(\beta)=\prod_{i=1}^d\pi_i(\beta_i)$, with marginal densities of one of two kinds.

\begin{assumptionP}
For each $i\in[d]$ there are $a_i\in(0,\infty)$ and constants $0<m_i\le M_i<\infty$ such that
\begin{equation}\label{eq:prior-bounds}
m_i(1+\abs{u})^{-(1+a_i)}\ \le\ \pi_i(u)\ \le\ M_i(1+\abs{u})^{-(1+a_i)}\qquad\text{for all } u\in\R .
\end{equation}
\end{assumptionP}

\begin{assumptionL}
The index set is partitioned as $[d]=H\cup J$ with $H\cap J=\emptyset$. For $i\in H$, $\pi_i$ satisfies \eqref{eq:prior-bounds} with some $a_i\in(0,\infty)$. For $j\in J$, $\inf_{\abs{u}\le 1}\pi_j(u)>0$, and for every $M>0$ there is $C_{j,M}<\infty$ with $\pi_j(u)\le C_{j,M}(1+\abs{u})^{-M}$ for all $u$. We set $a_j=+\infty$ for $j\in J$.
\end{assumptionL}

Under (P), $a_i$ is the prior tail index of $\beta_i$: the prior tail $\Pr(\abs{\beta_i}>t)$ is of exact order $t^{-a_i}$, and prior moments of order $m$ exist if and only if $m<a_i$. Cauchy priors with any location and scale satisfy \eqref{eq:prior-bounds} with $a_i=1$, and Student-$t_\nu$ priors with any location and scale satisfy it with $a_i=\nu$. Gaussian and Laplace priors with any location and scale are light-tailed coordinates in the sense of (L). Assumption (P) is the special case $J=\emptyset$ of (L).

Under either assumption the posterior is
\[
\post(\dd\beta\given y)=p(y)^{-1}L(\beta)\pi(\beta)\,\dd\beta,\qquad p(y)=\int_{\R^d}L(\beta)\pi(\beta)\,\dd\beta .
\]
Because $0<L\le 1$ and $\pi$ is a probability density, $0<p(y)\le 1$ and the posterior is always proper. We write $\E(\cdot\given y)$ for posterior expectations.

\subsection{The separation cone}

The \emph{separation cone} is the closed polyhedral convex cone
\begin{equation}\label{eq:K}
K=\{\beta\in\R^d:\ z_i^\T\beta\ge 0\ \text{for } i=1,\dots,n\}.
\end{equation}
A direction $\beta$ lies in $K$ if and only if the linear predictor $x_i^\T\beta$ is nonnegative for every success and nonpositive for every failure. Along such a direction each factor $G_i(rz_i^\T\beta)$ of \eqref{eq:likelihood} is nondecreasing in $r>0$, so the likelihood does not decay. Along a direction outside $K$, at least one factor tends to zero faster than any power of $r$ under (F).

In the terminology of \citet{AlbertAnderson1984}, the data are completely separated if $z_i^\T\beta>0$ for all $i$ and some $\beta$, and quasi-completely separated if $z_i^\T\beta\ge 0$ for all $i$, with equality for at least one $i$, for some $\beta\ne 0$. \citet[Section~2.1]{GhoshLiMitra2018} write $\mathcal C$ and $\mathcal Q$ for the sets of such vectors, and they define $\mathcal Q$ without requiring the absence of complete separation. With this convention $\mathcal C\cup\mathcal Q=K\setminus\{0\}$. The lineality space $K\cap(-K)=\{\beta:z_i^\T\beta=0\ \forall i\}$ is the null space of the design matrix $X$, since $z_i=\pm x_i$. Hence $K=\{0\}$ if and only if $X$ has full column rank and the data are neither completely nor quasi-completely separated; for full-rank designs this is the classical condition for existence of the maximum likelihood estimate \citep{AlbertAnderson1984,SantnerDuffy1986}.

\begin{definition}[Solitary separator]\label{def:solitary}
The predictor $X_j$ is a \emph{solitary separator} if $e_j\in K$ or $-e_j\in K$, that is, if $K\cap\R^{\{j\}}\ne\{0\}$.
\end{definition}

Equivalently, either $x_{ij}\ge 0$ for all $i$ with $y_i=1$ and $x_{ij}\le 0$ for all $i$ with $y_i=0$, or the reverse inequalities hold. Since $\mathcal C\cup\mathcal Q=K\setminus\{0\}$ and $K$ is a cone, \cref{def:solitary} coincides with Definition~1 of \citet{GhoshLiMitra2018}.

\subsection{Coordinate sections and the cost function}

Because the prior is a product, what matters is not only how many separating directions there are but also which coefficients they involve. For $S\subseteq[d]$, recall that $\R^S$ is the coordinate subspace in which only the coefficients indexed by $S$ may be nonzero. We call $K_S=K\cap\R^S$ the \emph{coordinate section} of $K$ on $S$. It is the set of separating directions that use only the predictors in $S$, and it coincides with the separation cone of the model from which the other predictors have been deleted.

\begin{figure}[t]
\centering
\includegraphics[width=\textwidth]{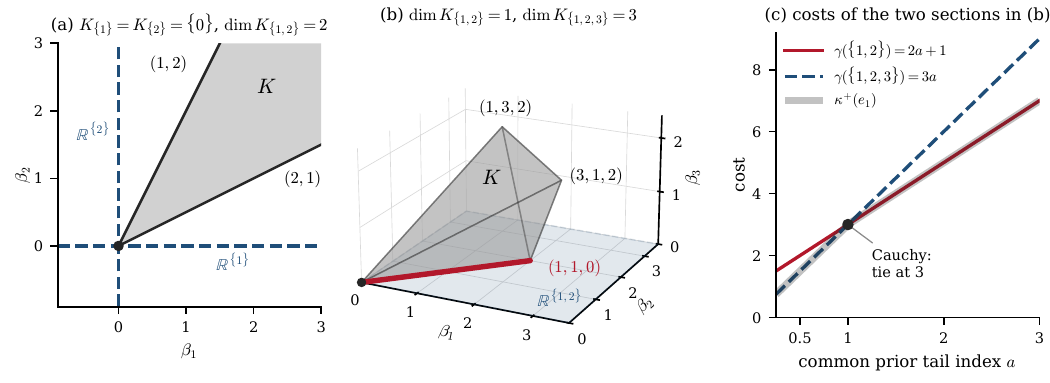}
\caption{Coordinate sections of two separation cones. (a) The cone $K=\cone\{(1,2),(2,1)\}$ of \cref{prop:fatcone} (shaded). It is two-dimensional, but it meets each coordinate axis (dashed) only at the origin, so that $K_{\{1\}}=K_{\{2\}}=\{0\}$ and the only nontrivial section is $K_{\{1,2\}}=K$. (b) The cone $K=\cone\{(1,1,0),(3,1,2),(1,3,2)\}$ of \cref{prop:logfactor}, truncated for display, and the coordinate plane $\R^{\{1,2\}}$. The section $K_{\{1,2\}}$ is the single ray through $(1,1,0)$ (thick line): its support has two coordinates, but its dimension is one. All other proper sections are trivial. (c) For the cone in (b) and a common prior tail index $a$, the costs $\cost(\{1,2\})=2(1+a)-1$ and $\cost(\{1,2,3\})=3(1+a)-3$ of the two sections that are admissible for $e_1$, and their minimum $\kappa^+(e_1)$ (grey band). The larger section is cheaper for $a<1$ and the smaller for $a>1$; under Cauchy priors, $a=1$, the two costs coincide.}
\label{fig:geometry}
\end{figure}

Two features of coordinate sections are used throughout, and \cref{fig:geometry} illustrates them on two designs analysed in \cref{sec:examples}. First, the dimension of $K_S$ is not the number of coordinates in $S$: it can take any value between $0$ and $\abs{S}$. A section can be trivial although $K$ is full-dimensional, as for the two coordinate axes in \cref{fig:geometry}(a), and it can be a single ray although its points have several nonzero coordinates, as for the coordinate plane in \cref{fig:geometry}(b). Second, the coordinates actually used by the section, $\supp K_S\subseteq S$, may form a proper subset of $S$; enlarging $S$ beyond the support adds coordinates without adding directions.

We write $s_i=1+a_i\in(1,\infty]$ for the exponent of the prior density of $\beta_i$. The cost defined next records the trade-off described in the Introduction: when all coefficients in $S$ are of order $t$, the prior density contributes the power $t^{-\sum_{i\in S}s_i}$ and the section $K_S$ returns the volume factor $t^{\dim K_S}$. A set is admissible for a functional $\ell$ when its section contains a direction along which $\ell^\T\beta$ increases, so that $\ell^\T\beta$ can be made large by moving out along $K_S$.

\begin{definition}[Cost and posterior tail index]\label{def:kappa}
For $S\subseteq[d]$ the \emph{cost} of $S$ is
\begin{equation}\label{eq:cost}
\cost(S)=\sum_{i\in S}(1+a_i)-\dim K_S,
\end{equation}
with $\cost(S)=\infty$ whenever $S$ contains a coordinate with $a_i=\infty$. Thus $\cost(\emptyset)=0$, and $\cost(S)\in(0,\infty]$ for every nonempty $S$ (\cref{lem:cost}(i)). For $\ell\in\R^d$, a set $S$ is \emph{$\ell$-admissible} if $\ell^\T v>0$ for some $v\in K_S$. Define
\begin{equation}\label{eq:kappa}
\begin{gathered}
\kappa^+(\ell)=\min\{\cost(S):\ S\ \text{is}\ \ell\text{-admissible}\},\\
\kappa^-(\ell)=\kappa^+(-\ell),\qquad \kappa(\ell)=\min\{\kappa^+(\ell),\kappa^-(\ell)\},
\end{gathered}
\end{equation}
with $\min\emptyset=+\infty$.
\end{definition}

Thus $\kappa^+(\ell)$ and $\kappa^-(\ell)$ refer to the upper and lower tails of $\ell^\T\beta$, and $\kappa(\ell)$ is the minimum of $\cost(S)$ over the sets $S$ for which $\ell^\T v\neq0$ for some $v\in K_S$. The empty set is never admissible. There are finitely many sets $S\subseteq[d]$, so the minimum in \eqref{eq:kappa} is attained whenever an $\ell$-admissible set exists; when none exists, $\kappa^+(\ell)=+\infty$ by convention and there is no minimiser. The following elementary properties are used repeatedly.

\begin{lemma}\label{lem:cost}
Under (L) (in particular under (P)), the following hold for every $\ell\in\R^d$.
\begin{enumerate}[label=(\roman*)]
\item For nonempty $S$, $\cost(S)\ge\sum_{i\in S}a_i>0$. Every $\ell$-admissible set meets $\supp\ell$. Consequently $\kappa^\pm(\ell)\ge\min\{a_i:\ell_i\ne 0\}$.
\item If $S$ is $\ell$-admissible and $S'=\supp K_S$, then $K_{S'}=K_S$, $S'$ is $\ell$-admissible and $\cost(S')\le\cost(S)$, with strict inequality if $S'\ne S$ and $\cost(S')<\infty$. In particular, if an $\ell$-admissible set exists, and hence whenever $\kappa^+(\ell)<\infty$, the minimum in \eqref{eq:kappa} is attained at an $\ell$-admissible set $S$ with $\supp K_S=S$.
\item Let $\mathcal W(\ell)$ be the set of nonzero linear subspaces $W\subseteq\R^d$ such that $\dim(W\cap K)=\dim W$ and $\ell^\T v>0$ for some $v\in W\cap K$. Then
\[
\kappa^+(\ell)=\min_{W\in\mathcal W(\ell)}\Bigl\{\sum_{i\in\supp W}(1+a_i)-\dim W\Bigr\}.
\]
\end{enumerate}
\end{lemma}

\begin{proof}
(i) $K_S\subseteq\R^S$ gives $\dim K_S\le\abs{S}$, hence $\cost(S)\ge\sum_{i\in S}(1+a_i)-\abs{S}=\sum_{i\in S}a_i$. If $S$ is $\ell$-admissible, then $\ell^\T v=\sum_{i\in S}\ell_iv_i>0$ for some $v\in\R^S$, so $\ell_i\ne0$ for some $i\in S$, and $\cost(S)\ge a_i$ for that $i$.

(ii) By definition of the support, $K_S\subseteq\R^{S'}$, so $K_S\subseteq K\cap\R^{S'}=K_{S'}$; conversely $S'\subseteq S$ gives $K_{S'}\subseteq K_S$. Hence $K_{S'}=K_S$, and admissibility is inherited. If $\cost(S')=\infty$, then $S'$, and therefore $S$, contains a coordinate with $a_i=\infty$, so that $\cost(S)=\infty$ as well. If $\cost(S')<\infty$, then $\cost(S)=\cost(S')+\sum_{i\in S\setminus S'}(1+a_i)$, which exceeds $\cost(S')$ if $S'\neq S$. For the last statement, the minimum over the finite, nonempty family of $\ell$-admissible sets is attained at some $S$, possibly with the value $+\infty$; then $S'$ is $\ell$-admissible with $\cost(S')\le\cost(S)$, so $S'$ attains the minimum as well, and $\supp K_{S'}=\supp K_S=S'$.

(iii) Let $W\in\mathcal W(\ell)$ and $S=\supp W$. Then $W\cap K\subseteq K_S$, so $\dim K_S\ge\dim(W\cap K)=\dim W$, and $S$ is $\ell$-admissible because $\ell^\T v>0$ for some $v\in W\cap K\subseteq K_S$. Hence $\cost(S)\le\sum_{i\in\supp W}(1+a_i)-\dim W$. Conversely, let $S$ be $\ell$-admissible and $W=\spn K_S\ne\{0\}$. Then $W\cap K\supseteq K_S$, so $\dim(W\cap K)=\dim W$, and $W\in\mathcal W(\ell)$. Since a set and its linear span have the same support, $\supp W=\supp K_S\subseteq S$, and therefore $\sum_{i\in\supp W}(1+a_i)-\dim W\le\cost(S)$.
\end{proof}

Part (iii) expresses $\kappa^+$ as a minimum over subspaces on which the likelihood is asymptotically flat, which is the form in which power-counting theorems are usually stated \citep{Weinberg1960,TerrinTaqqu1991}. Part (i) is the sharp form of the elementary observation that, because $L\le 1$, every prior moment that exists also exists a posteriori. \Cref{thm:main} shows that $\kappa(\ell)$ ranges from this prior bound, attained under the most severe separation, up to $+\infty$ in the absence of separation.

\section{Posterior tail indices and moment existence}\label{sec:main}

\subsection{Main results}

Propriety of the posterior is automatic in this setting. The results of this section concern four progressively finer properties: the polynomial rate at which the posterior tails of a linear functional decay, the existence of its posterior mean, the existence of its moments of higher order, and the behaviour at the critical order at which moments cease to exist. All four are read from the indices of \cref{def:kappa}.

\begin{theorem}\label{thm:main}
Assume (F) and (P). Then the posterior is proper, and for every $\ell\in\R^d$ the following hold.
\begin{enumerate}[label=(\alph*)]
\item\emph{Tail bounds.} If $\kappa^+(\ell)<\infty$, there are constants $0<c\le C<\infty$ such that
\begin{equation}\label{eq:main-bounds}
c\,t^{-\kappa^+(\ell)}\ \le\ \post(\ell^\T\beta>t\given y)\ \le\ C\,t^{-\kappa^+(\ell)}(\log t)^{d-1}\qquad\text{for all } t\ge 2 .
\end{equation}
If $\kappa^+(\ell)=\infty$, then for every $M>0$ there is $C_M<\infty$ with $\post(\ell^\T\beta>t\given y)\le C_Mt^{-M}$ for all $t\ge 1$.
\item\emph{Tail index.} $\displaystyle\lim_{t\to\infty}\frac{\log\post(\ell^\T\beta>t\given y)}{\log t}=-\kappa^+(\ell)$, with the conventions that $\log 0=-\infty$ and that the limit is $-\infty$ when $\kappa^+(\ell)=\infty$.
\item\emph{Moments.} For every $m>0$,
\[
\E\{(\ell^\T\beta)_+^m\given y\}<\infty\iff m<\kappa^+(\ell),\qquad
\E\{\abs{\ell^\T\beta}^m\given y\}<\infty\iff m<\kappa(\ell).
\]
In particular, if $\kappa(\ell)<\infty$, the absolute moment of the critical order $m=\kappa(\ell)$ is infinite; if $\kappa(\ell)=\infty$, the absolute moments of every order $m>0$ are finite.
\end{enumerate}
\end{theorem}

\begin{theorem}\label{thm:light}
Assume (F) and (L). Then all conclusions of \cref{thm:main} hold, with $\kappa^\pm(\ell)$ and $\kappa(\ell)$ defined by \eqref{eq:kappa} with $a_j=+\infty$ for $j\in J$. In particular, only sets $S\subseteq H$ contribute to $\kappa^+(\ell)$, and if every $\ell$-admissible set meets $J$, then $\ell^\T\beta$ has a posterior upper tail that decays faster than any power. Under (L) a light-tailed prior may have bounded support, in which case $\post(\ell^\T\beta>t\given y)$ can vanish for large $t$; part (b) is then to be read with the convention $\log 0=-\infty$.
\end{theorem}

The proofs are given in \cref{sec:proofs}. We collect some comments on the statements.

\begin{remark}[Interpretation]\label{rem:interpretation}
The following heuristic explains the form of the index. It is a guide to the proofs, which establish the bounds of \cref{thm:main} directly and do not rely on it. The likelihood is bounded below on a unit neighbourhood of $K$ and, under (F), is small far from $K$. One therefore expects the posterior tail of $\ell^\T\beta$ to behave like the prior mass of the part of such a neighbourhood on which $\ell^\T\beta>t$. Under the product prior, the region in which the coordinates in $S$ are of order $t$, the remaining coordinates are of order one and $\beta$ stays within a unit distance of $K_S$, has volume of order $t^{\dim K_S}$ and prior density of order $t^{-\sum_{i\in S}(1+a_i)}$. The lower bound in \eqref{eq:main-bounds} is obtained from this region for a minimising $S$ (\cref{prop:lower}). The substance of the upper bound (\cref{prop:upper}) is that no other region---intermediate scales at which different coefficients grow at different polynomial rates, boundary layers of $K$, or the lineality space of $K$ in rank-deficient designs---produces a heavier tail, apart from at most logarithmic factors. The heuristic also shows why coordinate sections, and not extreme rays, govern the index. An extreme ray $v$ of $K$ accounts for the set $S=\supp v$ with one free direction, but the section $K_S$ may contain further directions, which are gained at no additional cost in prior density; \cref{sec:spect} gives an instance.
\end{remark}

\begin{remark}[Dependence on the data and the prior]\label{rem:invariance}
The tail indices depend on the data only through the cone $K$, and on the prior only through the indices $a_i$. They do not depend on the link within (F), on the locations and scales of the priors, or on the magnitudes of the predictors beyond their effect on $K$. If the $j$th predictor is multiplied by a constant $c_j\neq0$, the coordinate sections are transformed by the diagonal map $\beta_j\mapsto\beta_j/c_j$, which preserves coordinate subspaces and dimensions, so that $\kappa(e_j)$ is unchanged. Reparametrisations that are not diagonal, such as centring a predictor in the presence of an intercept, change the coordinate sections. If the independent priors are then assigned to the new coefficients, the joint prior on the model changes as well, and the tail indices can change (\cref{sec:oneway,sec:spect}).
\end{remark}

\begin{remark}[Sign asymmetry]\label{rem:asymmetry}
The indices $\kappa^+(\ell)$ and $\kappa^-(\ell)$ are generally different. In \cref{prop:fatcone}, $\kappa^+(e_1)=2$ and $\kappa^-(e_1)=\infty$: the posterior of $\beta_1$ has an upper tail of exact order $t^{-2}$ and a lower tail that decays exponentially. Under separation it is common for only one of the two tails of a functional to be polynomially heavy, namely the tail in the direction of the separating cone. Absolute moments are governed by the heavier of the two tails, through $\kappa(\ell)$.
\end{remark}

\begin{remark}[Logarithmic factors]\label{rem:logs}
The logarithmic factor in \eqref{eq:main-bounds} cannot be removed in general: \cref{prop:logfactor} gives an example with $\post(\beta_1>t\given y)\ge c\,t^{-3}\log t$ and $\kappa^+(e_1)=3$. The posterior tail is therefore not always asymptotically a pure power law, that is, of the form $C\,t^{-\kappa^+(\ell)}\{1+o(1)\}$. Some care with terminology is needed here. \Cref{thm:main}(b) identifies $\kappa^+(\ell)$ as a logarithmic tail index, and part~(a) gives two-sided polynomial bounds; neither statement asserts that the tail is regularly varying. A logarithmic correction is compatible with regular variation, since $t^{-3}\log t$ is regularly varying with index $-3$. On the other hand, (P) permits the prior densities to oscillate between the bounds in \eqref{eq:prior-bounds}, and the posterior tail can inherit such oscillations, in which case it is not regularly varying although the bounds \eqref{eq:main-bounds} hold. Exact asymptotic equivalents are proved in this paper only for Cauchy priors in \cref{prop:fatcone,prop:centring}. The proof of \cref{lem:orthant} shows that the logarithmic exponent in the upper bound is controlled by the number of tied exponents in a chain of nested sets; determining the exact order of the tail in general is an open problem (\cref{sec:discussion}). The lower bound carries no logarithmic factor, and this is what makes the moment of the critical order $\kappa(\ell)$ infinite when $\kappa(\ell)$ is finite.
\end{remark}

\begin{remark}[Linear predictors and contrasts]\label{rem:predictor}
\Cref{thm:main} applies to any linear functional. For a covariate vector $x_0$, the tail index $\kappa(x_0)$ governs the existence of posterior moments of the linear predictor $x_0^\T\beta$, for every link satisfying (F); under the logit link, and only then, $x_0^\T\beta$ is the log-odds at $x_0$. For $\ell=e_j-e_k$ the index governs a contrast between two coefficients. Note that functionals of $\ell^\T\beta$ that are bounded, such as the fitted probability $F(x_0^\T\beta)$, have moments of all orders whatever the separation.
\end{remark}

\subsection{Consequences for individual coefficients}

We first record the case of no separation.

\begin{corollary}[No separation]\label{cor:nosep}
Assume (F) and (L). If $K=\{0\}$, then for every $\ell$ the tails of $\ell^\T\beta$ decay faster than any power, and all posterior moments of all orders of all linear functionals exist.
\end{corollary}

\begin{proof}
If $K=\{0\}$ then $K_S=\{0\}$ for every $S$, no set is admissible, and $\kappa^\pm(\ell)=\infty$.
\end{proof}

The next corollary concerns a single coefficient, $\ell=e_j$. A set $S$ is admissible for $e_j$ or for $-e_j$ if and only if $v_j\ne0$ for some $v\in K_S$, that is, if and only if $j\in\supp K_S$.

\begin{corollary}[Individual coefficients]\label{cor:coef}
Assume (F) and (L), and let $j\in H$.
\begin{enumerate}[label=(\alph*)]
\item $\E(\abs{\beta_j}^m\given y)<\infty$ for every $m<a_j$, whatever the data.
\item $\kappa(e_j)=a_j$ if and only if $X_j$ is a solitary separator. In that case $\E(\abs{\beta_j}^m\given y)=\infty$ for every $m\ge a_j$.
\item If $X_j$ is not a solitary separator, then $\kappa(e_j)\ge a_j+\min_{k\ne j}a_k$, with $\kappa(e_j)=\infty$ if $d=1$.
\item For $m>0$, $\E(\abs{\beta_j}^m\given y)<\infty$ if and only if $\cost(S)>m$ for every $S$ such that $j\in\supp K_S$ and $\sum_{i\in S}a_i\le m$.
\end{enumerate}
If $j\in J$, then all posterior moments of $\beta_j$ are finite.
\end{corollary}

\begin{proof}
Every $S$ with $j\in\supp K_S$ contains $j$, so if $j\in J$ every such set has infinite cost and $\kappa(e_j)=\infty$. Let $j\in H$. Part (a) follows from \cref{lem:cost}(i), which gives $\kappa(e_j)\ge a_j$, and \cref{thm:light}(c). For (b), if $X_j$ is a solitary separator then $K_{\{j\}}$ is one-dimensional, $j\in\supp K_{\{j\}}$, and $\cost(\{j\})=(1+a_j)-1=a_j$; combined with $\kappa(e_j)\ge a_j$ this gives $\kappa(e_j)=a_j$. The converse follows from (c), since $\min_{k\neq j}a_k>0$. For (c), let $j\in\supp K_S$. Then $j\in S$, and $S\ne\{j\}$, because $K_{\{j\}}=\{0\}$ when $X_j$ is not a solitary separator. Hence $S$ contains some $k\ne j$ and $\cost(S)\ge\sum_{i\in S}a_i\ge a_j+a_k$ by \cref{lem:cost}(i). If $d=1$ there is no admissible set. For (d), \cref{thm:light}(c) gives finiteness if and only if $\cost(S)>m$ for every $S$ with $j\in\supp K_S$; sets with $\sum_{i\in S}a_i>m$ satisfy this automatically, by \cref{lem:cost}(i).
\end{proof}

\begin{corollary}[Independent Cauchy priors]\label{cor:cauchy}
Assume (F), and let $\beta_1,\dots,\beta_d$ have independent Cauchy priors with arbitrary locations and scales. Then $\cost(S)=2\abs{S}-\dim K_S\ge\abs{S}$, and the following hold.
\begin{enumerate}[label=(\alph*)]
\item $\E(\abs{\beta_j}\given y)<\infty$ if and only if $X_j$ is not a solitary separator.
\item For $m>0$, $\E(\abs{\beta_j}^m\given y)<\infty$ if and only if $2\abs{S}-\dim K_S>m$ for every $S$ with $\abs{S}\le\lfloor m\rfloor$ and $j\in\supp K_S$.
\item $\E(\beta_j^2\given y)<\infty$ if and only if $X_j$ is not a solitary separator and there is no $k\ne j$ with $\dim K_{\{j,k\}}=2$.
\item $\E(\abs{\beta_j}^3\given y)<\infty$ if and only if $X_j$ is not a solitary separator, there is no $k\ne j$ with $j\in\supp K_{\{j,k\}}$, and there are no distinct $k,k'\ne j$ with $\dim K_{\{j,k,k'\}}=3$.
\end{enumerate}
\end{corollary}

\begin{proof}
Cauchy densities with any location and scale satisfy \eqref{eq:prior-bounds} with $a_i=1$. Part (a) is \cref{cor:coef}(b),(c) with $m=1$: $\kappa(e_j)=1$ for a solitary separator and $\kappa(e_j)\ge2$ otherwise. Part (b) is \cref{cor:coef}(d), since $\sum_{i\in S}a_i=\abs{S}\le m$ if and only if $\abs{S}\le\lfloor m\rfloor$. For (c), take $m=2$ in (b). If $\abs{S}=1$, then $S=\{j\}$, the condition $j\in\supp K_S$ means that $X_j$ is a solitary separator, and then $\cost(S)=1\le 2$. If $\abs{S}=2$, then $S=\{j,k\}$ with $k\ne j$, and $\cost(S)=4-\dim K_S\le 2$ if and only if $\dim K_S=2$; in that case $j\in\supp K_S$ automatically. For (d), take $m=3$. Sets of size one give the solitary-separator condition. Sets of size two have $\cost(S)=4-\dim K_S\le3$ exactly when $\dim K_S\ge1$, which holds whenever $j\in\supp K_S$. Sets of size three have $\cost(S)=6-\dim K_S\le 3$ exactly when $\dim K_S=3$, and then $j\in\supp K_S$ automatically.
\end{proof}

Part (a) is the result of \citet[Theorem~1 and Corollary~1]{GhoshLiMitra2018} for the logit and probit links, obtained here for all links satisfying (F); their Theorem~2 gives a necessary condition and a sufficient condition for general monotone links. Parts (b)--(d) are new. The condition $\dim K_{\{j,k\}}=2$ in (c) has a direct interpretation: the cone $K_{\{j,k\}}$ has nonempty interior in $\R^{\{j,k\}}$ if and only if there are $b_j,b_k$ with $z_{ij}b_j+z_{ik}b_k>0$ for every $i$ such that $(z_{ij},z_{ik})\ne(0,0)$, that is, if and only if the two predictors $X_j$ and $X_k$ alone strictly separate all observations on which they do not both vanish. When $X_k$ is the intercept this says that $X_j$ completely separates the data at a threshold. The posterior mean criterion of \citet{GhoshLiMitra2018} sees only single predictors; the variance criterion involves pairs, and the moment of order $m$ involves sets of at most $\lfloor m\rfloor$ predictors.

\begin{corollary}[Independent Student-$t$ priors]\label{cor:student}
Assume (F), and let $\beta_i$ have independent Student-$t_{\nu_i}$ priors with arbitrary locations and scales, $\nu_i>0$. Then:
\begin{enumerate}[label=(\alph*)]
\item $\E(\abs{\beta_j}^m\given y)<\infty$ for all $m<\nu_j$, whatever the data;
\item if $X_j$ is a solitary separator, $\E(\abs{\beta_j}^m\given y)<\infty$ if and only if $m<\nu_j$;
\item if $X_j$ is not a solitary separator, $\E(\abs{\beta_j}^m\given y)<\infty$ for all $m<\nu_j+\min_{k\neq j}\nu_k$; in particular, with a common $\nu$, all moments of order less than $2\nu$ exist;
\item in general, $\E(\abs{\beta_j}^m\given y)<\infty$ if and only if $\sum_{i\in S}(1+\nu_i)-\dim K_S>m$ for every $S$ with $j\in\supp K_S$.
\end{enumerate}
\end{corollary}

\begin{proof}
Student-$t_{\nu}$ densities satisfy \eqref{eq:prior-bounds} with $a_i=\nu_i$, and the statements are \cref{cor:coef}(a)--(d) together with \cref{thm:main}(c).
\end{proof}

Part (a) is the observation that prior moments pass to the posterior. Parts (b)--(d) show that it is sharp exactly for solitary separators, and that otherwise the moments available a posteriori extend at least to order $\nu_j+\min_{k\neq j}\nu_k$. For the $t_7$ priors used by \citet{GhoshLiMitra2018} as a compromise between Cauchy and normal priors, all posterior moments of order less than $7$ always exist, and all moments of $\beta_j$ of order less than $14$ exist unless $X_j$ is a solitary separator; the bound $14$ is attained in \cref{sec:oneway}.

\section{Proofs}\label{sec:proofs}

The proofs follow the heuristic of \cref{rem:interpretation}, but each step requires a device of its own. The difficulty lies in the upper bound, which must control the posterior mass of $\{\ell^\T\beta>t\}$ in every region of the parameter space at once, including regions in which different coefficients diverge at different rates and regions that leave $K$ slowly. Two tools make this possible. \Cref{lem:orthant} (\cref{sec:orthant}) is a power-counting criterion on the orthant: it decides when a product of negative powers of the quantities $1+\max_{k\in T}\lambda_k$ is integrable and gives the rate at which its tail integrals decay, all intermediate scales being accounted for by a decomposition into ordered sectors. \Cref{lem:triangulation} (\cref{sec:triangulation}) supplies the coordinates in which this criterion can be applied. It decomposes $\R^d$ into simplicial cones on each of which every coefficient $\beta_i$ and every signed linear predictor $z_r^\T\beta$ has a constant sign. In the coordinates $\lambda$ of such a cone, $\abs{\beta_i}$ is comparable to a maximum of the $\lambda_k$, and no cancellation can occur either in the prior factors or in the likelihood. \Cref{prop:upper} (\cref{sec:upper}) combines the two tools: on each simplicial cone the generators outside $K$ are suppressed by the likelihood, those inside $K$ are handled by power counting, and the resulting exponent is bounded below by the cost of an admissible coordinate set. \Cref{prop:lower} (\cref{sec:lower}) provides the matching lower bound by exhibiting a single region, a unit neighbourhood of a ball in a minimising section dilated to the scale $t$, whose posterior mass has the predicted order. Both propositions are proved under hypotheses slightly more general than (P), so that \cref{thm:main,thm:light} follow from them together in \cref{sec:proof-main}.

\subsection{Power counting on the orthant}\label{sec:orthant}

Let $p\ge1$, let $T_1,\dots,T_N$ be nonempty subsets of $[p]$, and let $s_1,\dots,s_N>0$. Define
\begin{equation}\label{eq:Phi}
\Phi(\lambda)=\prod_{r=1}^N\Bigl(1+\max_{k\in T_r}\lambda_k\Bigr)^{-s_r},\qquad \lambda\in\Rp^p,
\qquad\text{and}\qquad s(U)=\sum_{r:\,T_r\cap U\ne\emptyset}s_r\quad (U\subseteq[p]).
\end{equation}

\begin{lemma}\label{lem:orthant}
\begin{enumerate}[label=(\alph*)]
\item $\int_{\Rp^p}\Phi(\lambda)\,\dd\lambda<\infty$ if and only if $s(U)>\abs{U}$ for every nonempty $U\subseteq[p]$.
\item Suppose the condition in (a) holds, let $k_0\in[p]$, and let $\kappa_0=\min\{s(U)-\abs{U}:\ k_0\in U\subseteq[p]\}>0$. Then there is $C<\infty$ such that, for all $\tau\ge0$,
\[
\int_{\{\lambda\in\Rp^p:\ \lambda_{k_0}\ge\tau\}}\Phi(\lambda)\,\dd\lambda\ \le\ C\,(1+\tau)^{-\kappa_0}\{1+\log(1+\tau)\}^{p-1}.
\]
\end{enumerate}
\end{lemma}

\begin{proof}
For a permutation $\varpi$ of $[p]$ let $\Sigma_\varpi=\{\lambda\in\Rp^p:\lambda_{\varpi(1)}\ge\lambda_{\varpi(2)}\ge\dots\ge\lambda_{\varpi(p)}\}$ be the corresponding sector. The $p!$ sectors cover $\Rp^p$ and overlap only in Lebesgue-null sets, so it suffices to evaluate the integral over each sector. Fix $\varpi$ and write $\mu_q=\lambda_{\varpi(q)}$ and $U_q=\{\varpi(1),\dots,\varpi(q)\}$ for $q\in[p]$. On $\Sigma_\varpi$ we have $\max_{k\in T_r}\lambda_k=\mu_{\rho_r}$, where $\rho_r=\min\{q:\varpi(q)\in T_r\}$, so that
\[
\Phi(\lambda)=\prod_{q=1}^p(1+\mu_q)^{-\sigma_q},\qquad \sigma_q=\sum_{r:\,\rho_r=q}s_r .
\]
Since $\rho_r\le q$ if and only if $T_r\cap U_q\ne\emptyset$, we have $\sum_{q'\le q}\sigma_{q'}=s(U_q)$.

Two changes of variables now turn the powers into exponentials and the ordered region into an orthant. Substitute $\mu_q=e^{u_q}-1$. This maps $\{u_1\ge\dots\ge u_p\ge0\}$ onto the ordered region, with $\dd\mu_q=e^{u_q}\dd u_q$, and the integrand becomes $\prod_q e^{(1-\sigma_q)u_q}$. Next put $\delta_q=u_q-u_{q+1}$ for $q<p$ and $\delta_p=u_p$. This is a linear bijection with unit Jacobian from the ordered region onto $\Rp^p$, and $u_q=\sum_{q'\ge q}\delta_{q'}$. Exchanging the order of summation,
\[
\sum_{q=1}^p(1-\sigma_q)u_q=\sum_{q'=1}^p\delta_{q'}\sum_{q\le q'}(1-\sigma_q)=-\sum_{q'=1}^p\delta_{q'}\,E_{q'},\qquad E_{q}=s(U_q)-\abs{U_q}.
\]
Hence
\begin{equation}\label{eq:sector-exact}
\int_{\Sigma_\varpi}\Phi(\lambda)\,\dd\lambda=\prod_{q=1}^p\int_0^\infty e^{-\delta E_q}\,\dd\delta,
\end{equation}
which equals $\prod_q E_q^{-1}$ if $E_q>0$ for all $q$ and is infinite otherwise.

(a) By \eqref{eq:sector-exact}, the integral over $\Rp^p$ is finite if and only if $s(U)>\abs{U}$ for every set $U$ that occurs as a prefix set $U_q$ of some permutation. Every nonempty $U\subseteq[p]$ occurs in this way, for any permutation that lists the elements of $U$ first.

(b) Fix $\varpi$, and let $q_0$ be such that $\varpi(q_0)=k_0$. On $\Sigma_\varpi$, $\lambda_{k_0}=\mu_{q_0}\ge\tau$ if and only if $u_{q_0}\ge\theta:=\log(1+\tau)$, that is, if and only if $\sum_{q\ge q_0}\delta_q\ge\theta$. The variables $\delta_q$ with $q<q_0$ are unconstrained and contribute the finite factor $\prod_{q<q_0}E_q^{-1}$. For $q\ge q_0$ the set $U_q$ contains $k_0$, so $E_q\ge\kappa_0$. With $n=p-q_0+1$,
\begin{align*}
\int_{\{\delta\in\Rp^n:\ \sum_q\delta_q\ge\theta\}}e^{-\sum_{q\ge q_0}\delta_qE_q}\,\dd\delta
&\le\int_\theta^\infty e^{-\kappa_0\rho}\,\frac{\rho^{n-1}}{(n-1)!}\,\dd\rho\\
&\le\frac{e^{-\kappa_0\theta}(1+\theta)^{n-1}}{(n-1)!}\int_0^\infty(1+v)^{n-1}e^{-\kappa_0v}\,\dd v .
\end{align*}
The first inequality uses $E_q\ge\kappa_0$ and the identity $\int_{\Rp^n}g(\sum_q\delta_q)\,\dd\delta=\int_0^\infty g(\rho)\,\rho^{n-1}/(n-1)!\,\dd\rho$, valid for measurable $g\ge0$: the set $\{\delta\in\Rp^n:\sum_q\delta_q\le\rho\}$ has Lebesgue measure $\rho^n/n!$, so the image of Lebesgue measure on $\Rp^n$ under the map $\delta\mapsto\sum_q\delta_q$ has density $\rho^{n-1}/(n-1)!$ on $(0,\infty)$. The second inequality follows from the substitution $\rho=\theta+v$ and the bound $(\theta+v)^{n-1}\le(1+\theta)^{n-1}(1+v)^{n-1}$. Since $e^{-\kappa_0\theta}=(1+\tau)^{-\kappa_0}$ and $n\le p$, summing over the $p!$ sectors proves (b).
\end{proof}

\begin{remark}[On \cref{lem:orthant}]\label{rem:orthant-attribution}
Part (a) can also be derived from known results. Since $1+\max_{k\in T}\lambda_k\le 1+\sum_{k\in T}\lambda_k\le\abs{T}(1+\max_{k\in T}\lambda_k)$, the integral of $\Phi$ converges if and only if the Euler--Mellin integral $\int_{\Rp^p}\prod_r f_r(\lambda)^{-s_r}\dd\lambda$ with $f_r(\lambda)=1+\sum_{k\in T_r}\lambda_k$ converges. For polynomials with positive coefficients and exponents $s_r>0$, and under the hypothesis that the Minkowski sum of the Newton polytopes $\mathrm{Newt}(f_r)$ is full-dimensional, \citet[Theorem~1.6]{MatsubaraHeoMizeraTelen2023} show that the integral of $\prod_rf_r^{-s_r}\lambda^{\nu}$ with respect to $\dd\lambda_1\cdots\dd\lambda_p/(\lambda_1\cdots\lambda_p)$ converges absolutely if and only if $\nu$ lies in the interior of the Minkowski sum $\sum_rs_r\,\mathrm{Newt}(f_r)$ of the scaled Newton polytopes; Lebesgue measure corresponds to $\nu=(1,\dots,1)$. Sufficiency of conditions of this type, for polynomials that are completely non-vanishing on the positive orthant, was established earlier by \citet{NilssonPassare2013} and \citet{BerkeschForsgardPassare2014}. Here $\mathrm{Newt}(f_r)=\conv\{0,e_k:k\in T_r\}$, the Minkowski sum is the polymatroid $\{x\in\Rp^p:\sum_{k\in U}x_k\le s(U)\ \text{for all}\ U\}$, and the interior condition is exactly $s(U)>\abs{U}$ for all nonempty $U$. The full-dimensionality hypothesis holds if and only if $\bigcup_rT_r=[p]$; otherwise some $k$ has $s(\{k\})=0$ and the integral diverges trivially. The decomposition into ordered sectors is the device of \citet{Hepp1966}. \citet[Proposition~2.9]{Panzer2023} proves a closely related convergence criterion, for projective Mellin integrals of a single tropical polynomial and of the corresponding Feynman integrand, by the same argument and with an analogous product formula on each sector, and \citet{Borinsky2023} bounds polynomials that are completely non-vanishing on the positive orthant above and below by constant multiples of their tropical approximations. We have given the proof because the exact sector formula \eqref{eq:sector-exact} yields the tail estimate (b) directly. It also shows that the exponent $p-1$ of the logarithm can be replaced by $\max_\varpi(N_\varpi-1)_+$, where $N_\varpi$ is the number of indices $q\ge q_0$ with $E_q=\kappa_0$ in the sector $\Sigma_\varpi$; a sector with $N_\varpi=0$ contributes a term of smaller order and no logarithm.
\end{remark}

\subsection{A triangulation adapted to the separation geometry}\label{sec:triangulation}

Let $\mathcal A$ be the finite set of hyperplanes in $\R^d$ consisting of the coordinate hyperplanes $\{\beta_i=0\}$, $i\in[d]$, and the hyperplanes $\{z_r^\T\beta=0\}$ for those $r\in[n]$ with $z_r\ne0$.

\begin{lemma}\label{lem:triangulation}
There is a finite family $\mathcal T$ of simplicial cones $C=\cone\{g_1,\dots,g_d\}$, each generated by $d$ linearly independent vectors, with the following properties.
\begin{enumerate}[label=(\roman*)]
\item $\bigcup_{C\in\mathcal T}C=\R^d$, and distinct cones in $\mathcal T$ intersect in Lebesgue-null sets.
\item For each $C\in\mathcal T$ with generators $g_1,\dots,g_d$: for every $i\in[d]$ the coordinates $g_{1,i},\dots,g_{d,i}$ are either all $\ge0$ or all $\le0$; and for every $r\in[n]$ the numbers $z_r^\T g_1,\dots,z_r^\T g_d$ are either all $\ge0$ or all $\le0$.
\end{enumerate}
Consequently, for $C\in\mathcal T$ and $\beta=\sum_{k=1}^d\lambda_kg_k$ with $\lambda\in\Rp^d$:
\begin{enumerate}[label=(\alph*)]
\item For each $i$, the set $T_i=\{k:g_{k,i}\ne0\}$ is nonempty, $\abs{\beta_i}=\sum_k\lambda_k\abs{g_{k,i}}$, and there are constants $0<b_C\le B_C$ such that $b_C(1+\max_{k\in T_i}\lambda_k)\le 1+\abs{\beta_i}\le B_C(1+\max_{k\in T_i}\lambda_k)$.
\item If $g_k\notin K$, there is $r\in[n]$ with $z_r^\T g_k<0$, and then $z_r^\T\beta\le-\lambda_k\abs{z_r^\T g_k}$ for all $\lambda\in\Rp^d$.
\item Let $\mathsf F=\{k:g_k\in K\}$. For $U\subseteq\mathsf F$, let $C_U=\cone\{g_k:k\in U\}$ and $S(U)=\{i:T_i\cap U\ne\emptyset\}$. Then $C_U\subseteq K_{S(U)}$, $\supp C_U=S(U)$ and $\dim C_U=\abs{U}$. In particular $\dim K_{S(U)}\ge\abs{U}$ and $\abs{S(U)}\ge\abs{U}$.
\end{enumerate}
\end{lemma}

\begin{proof}
Each hyperplane $H\in\mathcal A$ is the zero set of a nonzero linear form $f_H$. The complement of $\bigcup_{H\in\mathcal A}H$ is open and dense, and its connected components, the chambers, are the nonempty sets of the form $\{\beta:\epsilon_Hf_H(\beta)>0\ \text{for all}\ H\in\mathcal A\}$ with $\epsilon\in\{-1,1\}^{\mathcal A}$. There are finitely many chambers, and the closure of a chamber is the full-dimensional polyhedral cone $Q=\{\beta:\epsilon_Hf_H(\beta)\ge0\ \text{for all}\ H\}$. The closures cover $\R^d$, and two distinct closures intersect inside a hyperplane of $\mathcal A$ on which their sign vectors differ. Each $Q$ lies in a closed orthant, because $\mathcal A$ contains the coordinate hyperplanes, and is therefore pointed. A pointed full-dimensional polyhedral cone is generated by its finitely many extreme rays, and there is a linear form $h$ that is positive on $Q\setminus\{0\}$; then $Q\cap\{h=1\}$ is a $(d-1)$-dimensional polytope whose vertices represent the extreme rays. Every polytope admits a triangulation that uses only its vertices \citep[see, e.g.,][]{DeLoeraRambauSantos2010,Ziegler1995}. Coning over the simplices of such a triangulation decomposes $Q$ into simplicial cones whose generators are extreme rays of $Q$, are linearly independent (because affinely independent points of $\{h=1\}$ are linearly independent), and whose pairwise intersections are proper faces. Taking all these cones over all chambers gives $\mathcal T$ with property (i). Property (ii) holds because all generators of $C$ lie in the same closed chamber $Q$, on which every $f_H$ has a constant weak sign.

(a) The generators form a basis of $\R^d$, so the $i$th coordinate functional does not vanish on all of them, and $T_i\ne\emptyset$. By (ii) all nonzero $g_{k,i}$ have the same sign, which gives $\abs{\beta_i}=\sum_k\lambda_k\abs{g_{k,i}}$. The bounds follow with $b_C=\min\{1,\min_{i}\min_{k\in T_i}\abs{g_{k,i}}\}$ and $B_C=1+\max_i\sum_k\abs{g_{k,i}}$.

(b) If $g_k\notin K$, some $r$ has $z_r^\T g_k<0$, and by (ii) $z_r^\T g_{k'}\le0$ for all $k'$. Hence $z_r^\T\beta=\sum_{k'}\lambda_{k'}z_r^\T g_{k'}\le\lambda_kz_r^\T g_k$.

(c) $C_U\subseteq K$ because $K$ is a convex cone. For $v=\sum_{k\in U}\lambda_kg_k$, the terms of $v_i=\sum_{k\in U}\lambda_kg_{k,i}$ have a common sign by (ii), so $v_i\ne0$ for some $v\in C_U$ if and only if $T_i\cap U\ne\emptyset$. Thus $\supp C_U=S(U)$, $C_U\subseteq\R^{S(U)}\cap K=K_{S(U)}$, and $\dim C_U=\abs{U}$ by linear independence. Finally $\abs{U}=\dim C_U\le\dim K_{S(U)}\le\abs{S(U)}$.
\end{proof}

\subsection{The upper bound}\label{sec:upper}

For exponents $s=(s_1,\dots,s_d)\in(1,\infty)^d$ we write $\cost_s(S)=\sum_{i\in S}s_i-\dim K_S$ and $\kappa_s^+(\ell)=\min\{\cost_s(S):S\ \text{is}\ \ell\text{-admissible}\}$. Under (P), $s_i=1+a_i$ and $\kappa_s^+=\kappa^+$.

\begin{proposition}\label{prop:upper}
Assume (F), and suppose that the prior density satisfies $\pi(\beta)\le B_\pi\prod_{i=1}^d(1+\abs{\beta_i})^{-s_i}$ for some $B_\pi<\infty$ and $s\in(1,\infty)^d$. Let $\ell\in\R^d$. If $\kappa_s^+(\ell)<\infty$, there is $C<\infty$ such that
\[
\post(\ell^\T\beta>t\given y)\le C\,t^{-\kappa_s^+(\ell)}(\log t)^{d-1}\qquad\text{for all } t\ge2 .
\]
If $\kappa_s^+(\ell)=\infty$, then for every $M>0$ there is $C_M<\infty$ with $\post(\ell^\T\beta>t\given y)\le C_Mt^{-M}$ for all $t\ge1$.
\end{proposition}

\begin{proof}
By \cref{lem:triangulation}(i), $\post(\ell^\T\beta>t\given y)=\sum_{C\in\mathcal T}\post(\ell^\T\beta>t,\ \beta\in C\given y)$, and it suffices to bound each term. Fix $C\in\mathcal T$ with generators $g_1,\dots,g_d$, let $\Gamma=[g_1\cdots g_d]$, and split the generators into the \emph{free} set $\mathsf F=\{k:g_k\in K\}$ and the \emph{decaying} set $\mathsf D=[d]\setminus\mathsf F$. Changing variables to $\beta=\Gamma\lambda$,
\begin{equation}\label{eq:change}
\post(\ell^\T\beta>t,\ \beta\in C\given y)=\frac{\abs{\det\Gamma}}{p(y)}\int_{\Rp^d}\mathbf 1\{\ell^\T\Gamma\lambda>t\}\,L(\Gamma\lambda)\,\pi(\Gamma\lambda)\,\dd\lambda .
\end{equation}
Fix $M>1$; it will be chosen at the end.

\emph{Likelihood.} For each $k\in\mathsf D$ choose $r_k$ as in \cref{lem:triangulation}(b), and put $c_k=\abs{z_{r_k}^\T g_k}>0$. For a row $r$ let $\mathsf D_r=\{k\in\mathsf D:r_k=r\}$. Since every factor of $L$ is at most one, monotonicity of $G_r$, \cref{lem:triangulation}(b) and (F) give
\[
L(\Gamma\lambda)\le\prod_{r:\,\mathsf D_r\ne\emptyset}G_r(z_r^\T\Gamma\lambda)\le\prod_{r:\,\mathsf D_r\ne\emptyset}\ \min_{k\in\mathsf D_r}C_{dM}(1+c_k\lambda_k)^{-dM}.
\]
Using $1+c_k\lambda_k\ge\min(1,c_k)(1+\lambda_k)$, and bounding a minimum of nonnegative numbers by their geometric mean, we obtain, since $\abs{\mathsf D_r}\le d$,
\begin{equation}\label{eq:lik-bound}
L(\Gamma\lambda)\le B_1\prod_{k\in\mathsf D}(1+\lambda_k)^{-M},
\end{equation}
with $B_1$ depending on $M$ and on the cone $C$ but not on $\lambda$.

\emph{Prior.} By \cref{lem:triangulation}(a), $(1+\abs{\beta_i})^{-s_i}\le b_C^{-s_i}(1+\max_{k\in T_i}\lambda_k)^{-s_i}$. Let $I_{\mathsf F}=\{i:T_i\cap\mathsf F\ne\emptyset\}$. For $i\in I_{\mathsf F}$ we use $\max_{k\in T_i}\lambda_k\ge\max_{k\in T_i\cap\mathsf F}\lambda_k$, and for $i\notin I_{\mathsf F}$ we bound the factor by one. This gives
\begin{equation}\label{eq:prior-bound-F}
\pi(\Gamma\lambda)\le B_2\,\Psi(\lambda_{\mathsf F}),\qquad \Psi(\lambda_{\mathsf F})=\prod_{i\in I_{\mathsf F}}\Bigl(1+\max_{k\in T_i\cap\mathsf F}\lambda_k\Bigr)^{-s_i},
\end{equation}
where $\lambda_{\mathsf F}=(\lambda_k)_{k\in\mathsf F}$ and $\Psi\equiv1$ if $\mathsf F=\emptyset$.

\emph{Power counting for $\Psi$.} The function $\Psi$ is of the form \eqref{eq:Phi} on $\Rp^{\mathsf F}$, with the nonempty sets $T_i\cap\mathsf F$, $i\in I_{\mathsf F}$, and exponents $s_i>0$. For nonempty $U\subseteq\mathsf F$ the corresponding set function is $s^{\mathsf F}(U)=\sum_{i:\,T_i\cap U\ne\emptyset}s_i=\sum_{i\in S(U)}s_i$, with $S(U)$ as in \cref{lem:triangulation}(c). Since $s_i>1$ and $\abs{S(U)}\ge\abs{U}$, we have $s^{\mathsf F}(U)>\abs{S(U)}\ge\abs{U}$, so $\int\Psi<\infty$ by \cref{lem:orthant}(a). Moreover, for $k_0\in\mathsf F$ and $U\ni k_0$, \cref{lem:triangulation}(c) gives $\dim K_{S(U)}\ge\abs{U}$, hence
\begin{equation}\label{eq:sU-bound}
s^{\mathsf F}(U)-\abs{U}\ \ge\ \sum_{i\in S(U)}s_i-\dim K_{S(U)}=\cost_s(S(U)).
\end{equation}
Inequality \eqref{eq:sU-bound} is the point at which the geometry of the cone enters the estimate: each family $U$ of free generators spans a cone inside the coordinate section $K_{S(U)}$, so that the power-counting exponent of $U$ is at least the cost of that section. If in addition $\ell^\T g_{k_0}>0$, then $S(U)$ is $\ell$-admissible, because $g_{k_0}\in C_U\subseteq K_{S(U)}$. Hence the exponent $\kappa_0$ of \cref{lem:orthant}(b), applied to $\Psi$ with this $k_0$, satisfies $\kappa_0\ge\kappa_s^+(\ell)$.

\emph{The event.} Let $T_\ell=\{k:\ell^\T g_k>0\}$ and $c_\ell=d\max_k\abs{\ell^\T g_k}$. On $C$, $\ell^\T\beta=\sum_k\lambda_k\ell^\T g_k\le\sum_{k\in T_\ell}\lambda_k\ell^\T g_k\le c_\ell\max_{k\in T_\ell}\lambda_k$. Therefore $\{\ell^\T\Gamma\lambda>t\}$ is empty for $t>0$ if $T_\ell=\emptyset$, and otherwise
\[
\{\ell^\T\Gamma\lambda>t\}\subseteq\bigcup_{k\in T_\ell}\{\lambda_k>\tau\},\qquad \tau=t/c_\ell .
\]

\emph{Integration.} Let $A_M=\int_0^\infty(1+u)^{-M}\dd u<\infty$. By \eqref{eq:change}, \eqref{eq:lik-bound} and \eqref{eq:prior-bound-F}, the contribution of $\{\lambda_k>\tau\}$ is at most a constant multiple of
\[
\int_{\{\lambda_k>\tau\}}\prod_{k'\in\mathsf D}(1+\lambda_{k'})^{-M}\,\Psi(\lambda_{\mathsf F})\,\dd\lambda .
\]
If $k\in\mathsf D$, this is at most $A_M^{\abs{\mathsf D}-1}(M-1)^{-1}(1+\tau)^{-(M-1)}\int\Psi$. If $k\in\mathsf F$, it is at most $A_M^{\abs{\mathsf D}}\int_{\{\lambda_k\ge\tau\}}\Psi$, which by \cref{lem:orthant}(b) and the bound $\kappa_0\ge\kappa_s^+(\ell)$ is at most a constant multiple of $(1+\tau)^{-\kappa_s^+(\ell)}\{1+\log(1+\tau)\}^{\abs{\mathsf F}-1}$.

\emph{Conclusion.} Suppose $\kappa_s^+(\ell)<\infty$ and take $M=\kappa_s^+(\ell)+1$. For $t\ge2$ we have $(1+t/c_\ell)^{-\kappa}\le c_\ell^{\kappa}t^{-\kappa}$ and $1+\log(1+t/c_\ell)\le B_3\log t$, and $\abs{\mathsf F}\le d$. Summing over $k\in T_\ell$ and over the finitely many $C\in\mathcal T$ gives the first claim. Suppose now $\kappa_s^+(\ell)=\infty$. Then $[d]$ is not $\ell$-admissible, so $\ell^\T v\le0$ for all $v\in K_{[d]}=K$. Consequently $\ell^\T g_k\le0$ for every free generator, $T_\ell\cap\mathsf F=\emptyset$ for every $C\in\mathcal T$, and only decaying generators contribute. Their contributions are $O(t^{-(M-1)})$ for every $M>1$, which proves the second claim.
\end{proof}

\subsection{The lower bound}\label{sec:lower}

\begin{proposition}\label{prop:lower}
Assume (F) and that $\pi(\beta)=\prod_i\pi_i(\beta_i)$. Let $\ell\in\R^d$ and let $S$ be $\ell$-admissible. Suppose that for $i\in S$ there are $m_i>0$ and $s_i<\infty$ with $\pi_i(u)\ge m_i(1+\abs{u})^{-s_i}$ for all $u$, and that $\inf_{\abs{u}\le1}\pi_i(u)>0$ for $i\notin S$. Then there is $c>0$ such that
\[
\post(\ell^\T\beta>t\given y)\ \ge\ c\,t^{-(\sum_{i\in S}s_i-\dim K_S)}\qquad\text{for all } t\ge1 .
\]
\end{proposition}

\begin{proof}
Let $V=\spn K_S\subseteq\R^S$ and $p_S=\dim V=\dim K_S$; since $S$ is admissible, $K_S\ne\{0\}$ and $p_S\ge1$. The convex cone $K_S$ has nonempty interior relative to $V$. Choose $v_1\in K_S$ with $\ell^\T v_1>0$ and $w_1$ in the relative interior of $K_S$; for small $\epsilon>0$ the point $v_1+\epsilon w_1$ lies in the relative interior and satisfies $\ell^\T(v_1+\epsilon w_1)>0$. Normalising, we obtain $v_0$ in the relative interior of $K_S$ with $\norm{v_0}=1$ and $\ell^\T v_0>0$. Choose $r\in(0,1]$ so small that $B_V(v_0,r)\subseteq K_S$ and $\ell^\T u\ge\eta:=\ell^\T v_0/2$ for all $u\in B_V(v_0,r)$.

The test region is a ball of radius proportional to $\rho$ inside the section, thickened by a unit ball in the orthogonal directions. For $\rho>0$ let
\[
A_\rho=\bigl\{v+w:\ v\in B_V(\rho v_0,\rho r),\ w\in V^\perp,\ \norm{w}\le1\bigr\}.
\]
By the orthogonal decomposition $\R^d=V\oplus V^\perp$, the Lebesgue measure of $A_\rho$ is $\omega_{p_S}\omega_{d-p_S}(\rho r)^{p_S}$, where $\omega_k$ is the volume of the unit ball in $\R^k$ and $\omega_0=1$. Let $\beta=v+w\in A_\rho$. Since $K_S$ is a cone, $v\in\rho B_V(v_0,r)\subseteq K_S\subseteq K$, and $\ell^\T v\ge\rho\eta$. We then have the following.
\begin{enumerate}[label=(\roman*)]
\item $\ell^\T\beta\ge\rho\eta-\norm{\ell}$.
\item $z_i^\T\beta\ge z_i^\T v-\norm{z_i}\ge-\norm{z_i}$ for every $i$, so by monotonicity $L(\beta)\ge L_0:=\prod_iG_i(-\norm{z_i})>0$.
\item For $i\notin S$, $v_i=0$ because $V\subseteq\R^S$, so $\abs{\beta_i}=\abs{w_i}\le1$ and $\pi_i(\beta_i)\ge b_i:=\inf_{\abs{u}\le1}\pi_i(u)>0$.
\item For $i\in S$, $\abs{\beta_i}\le\norm{v}+1\le2\rho+1$, so $\pi_i(\beta_i)\ge m_i(2+2\rho)^{-s_i}$.
\end{enumerate}
Hence
\[
\post(A_\rho\given y)\ \ge\ \frac{L_0}{p(y)}\prod_{i\notin S}b_i\prod_{i\in S}m_i\ \omega_{p_S}\omega_{d-p_S}r^{p_S}\ \rho^{p_S}(2+2\rho)^{-\sum_{i\in S}s_i}.
\]
Take $\rho=(t+\norm{\ell}+1)/\eta$. Then $A_\rho\subseteq\{\ell^\T\beta>t\}$ by (i). For $t\ge1$ we have $t/\eta\le\rho\le(2+\norm{\ell})t/\eta$ and $2+2\rho\le B t$ for a constant $B$, so that $\rho^{p_S}(2+2\rho)^{-\sum_Ss_i}\ge c\,t^{p_S-\sum_Ss_i}$. Since $p_S-\sum_{i\in S}s_i=-(\sum_{i\in S}s_i-\dim K_S)$, the proof is complete.
\end{proof}

\subsection{Proofs of Theorems~\ref{thm:main} and~\ref{thm:light}}\label{sec:proof-main}

\begin{proof}[Proof of \cref{thm:main}]
Propriety was shown in \cref{sec:setting}. Under (P), we have $\pi(\beta)\le(\prod_iM_i)\prod_i(1+\abs{\beta_i})^{-s_i}$ with exponents $s_i=1+a_i\in(1,\infty)$, so \cref{prop:upper} gives the upper bound in (a) and the statement for $\kappa^+(\ell)=\infty$. If $\kappa^+(\ell)<\infty$, let $S$ attain the minimum in \eqref{eq:kappa}. The lower bound in \eqref{eq:prior-bounds} gives $\pi_i(u)\ge m_i(1+\abs{u})^{-(1+a_i)}$ for $i\in S$ and $\inf_{\abs{u}\le1}\pi_i(u)\ge m_i2^{-(1+a_i)}>0$ for $i\notin S$, so \cref{prop:lower} gives the lower bound in (a).

Part (b) follows from (a): if $\kappa^+(\ell)<\infty$, taking logarithms in \eqref{eq:main-bounds} and dividing by $\log t$ gives $-\kappa^+(\ell)+O(1/\log t)\le\log\post(\ell^\T\beta>t\given y)/\log t\le-\kappa^+(\ell)+O(\log\log t/\log t)$; if $\kappa^+(\ell)=\infty$, the ratio is eventually at most $-M$ for every $M$.

For (c), $\E\{(\ell^\T\beta)_+^m\given y\}=\int_0^\infty mt^{m-1}\post(\ell^\T\beta>t\given y)\,\dd t$. The integral over $[0,2]$ is finite. If $m<\kappa^+(\ell)$, the upper bound in (a) makes the integrand $O(t^{m-1-\kappa^+(\ell)}(\log t)^{d-1})$, which is integrable on $[2,\infty)$; this includes the case $\kappa^+(\ell)=\infty$. If $m\ge\kappa^+(\ell)$, the lower bound makes the integrand at least $mc\,t^{m-1-\kappa^+(\ell)}\ge mc\,t^{-1}$ on $[2,\infty)$, which is not integrable. The statement for $\abs{\ell^\T\beta}^m=(\ell^\T\beta)_+^m+(-\ell^\T\beta)_+^m$ follows by applying this to $\ell$ and $-\ell$.
\end{proof}

\begin{proof}[Proof of \cref{thm:light}]
Propriety is as before. For the upper bound, fix $M_0>1$. By (L), $\pi(\beta)\le B_\pi\prod_i(1+\abs{\beta_i})^{-s_i}$ with $s_i=1+a_i$ for $i\in H$ and $s_j=M_0$ for $j\in J$, all in $(1,\infty)$. For $S\subseteq H$, $\cost_s(S)=\cost(S)$. If $S\cap J\ne\emptyset$, then $\cost_s(S)\ge M_0-\dim K_S\ge M_0-d$. Hence $\kappa_s^+(\ell)\ge\min\{\kappa^+(\ell),M_0-d\}$, where $\kappa^+(\ell)$ is defined with $a_j=\infty$ on $J$. If $\kappa^+(\ell)<\infty$, choose $M_0=\kappa^+(\ell)+d$; then $\kappa_s^+(\ell)\ge\kappa^+(\ell)$, with equality because a minimising set $S\subseteq H$ has $\cost_s(S)=\cost(S)$, and \cref{prop:upper} gives $\post(\ell^\T\beta>t\given y)\le C t^{-\kappa^+(\ell)}(\log t)^{d-1}$ for $t\ge2$. Only this one value of $M_0$ is used, so no uniformity in $M_0$ is required.

Suppose now that $\kappa^+(\ell)=\infty$, and let $M>0$. Choose the artificial exponent $M_0=M+d+1$, so that $\kappa_s^+(\ell)\ge M_0-d=M+1$. If $\kappa_s^+(\ell)=\infty$, \cref{prop:upper} gives $\post(\ell^\T\beta>t\given y)\le C_Mt^{-M}$ for $t\ge1$ directly. If $\kappa_s^+(\ell)<\infty$, it gives, for $t\ge2$,
\[
\post(\ell^\T\beta>t\given y)\le C\,t^{-\kappa_s^+(\ell)}(\log t)^{d-1}\le C\,t^{-M}\cdot t^{-1}(\log t)^{d-1}\le C'\,t^{-M},
\]
because $t^{-1}(\log t)^{d-1}$ is bounded on $[2,\infty)$; the logarithmic factor is absorbed by the one spare power of $t$. For $1\le t<2$ the probability is at most $1\le2^Mt^{-M}$. Hence $\post(\ell^\T\beta>t\given y)\le C_Mt^{-M}$ for all $t\ge1$. The exponent $M_0$ and the constant depend on $M$, which is permitted, since the claim is a separate bound for each $M$.

For the lower bound, let $S$ attain $\kappa^+(\ell)<\infty$; then $S\subseteq H$. For $i\in S$, \eqref{eq:prior-bounds} gives $\pi_i(u)\ge m_i(1+\abs{u})^{-(1+a_i)}$. For $i\in H\setminus S$, $\inf_{\abs{u}\le1}\pi_i(u)\ge m_i2^{-(1+a_i)}>0$, and for $i\in J$ the same infimum is positive by (L). \Cref{prop:lower} gives $\post(\ell^\T\beta>t\given y)\ge c\,t^{-\kappa^+(\ell)}$ for $t\ge1$. Parts (b) and (c) follow from (a) exactly as in the proof of \cref{thm:main}; in (b), when $\kappa^+(\ell)=\infty$ the ratio is at most $-M$ for all large $t$ and every $M$, including those $t$, if any, at which the probability vanishes.
\end{proof}

\section{Worked examples and consequences}\label{sec:examples}

The examples of this section are small designs, each chosen to isolate one of the mechanisms contained in \cref{thm:main,thm:light}; a data set in which several of them act together is analysed in \cref{sec:spect}. Throughout this section the link is logistic, so that $G_i=\sigma$ for every $i$, and all statements about tail indices hold verbatim for any link satisfying (F). We write $\varphi$ for the standard Cauchy density.

\subsection{Finite posterior mean, infinite posterior variance}\label{sec:fatcone}

The first example shows that complete separation without a solitary separator can leave the posterior mean finite and the posterior variance infinite. It also shows that the tail index is not determined by the extreme rays of $K$: both extreme rays below have full support, and a count based on rays alone would suggest the value $3$ rather than $2$.

\begin{proposition}\label{prop:fatcone}
Let $d=2$, $x_1=(2,-1)$, $x_2=(-1,2)$, $y_1=y_2=1$, with no intercept, and let $\beta_1,\beta_2$ be independent standard Cauchy. Then:
\begin{enumerate}[label=(\roman*)]
\item $K=\cone\{(1,2),(2,1)\}\subseteq\Rp^2$, the data are completely separated, $K_{\{1\}}=K_{\{2\}}=\{0\}$, and neither predictor is a solitary separator. Hence $\kappa^+(e_1)=\cost(\{1,2\})=2$ and $\kappa^-(e_1)=\infty$.
\item $\displaystyle\lim_{t\to\infty}t^2\,\post(\beta_1>t\given y)=\frac{3}{4\pi^2p(y)}$.
\item $\post(\beta_1<-t\given y)\le e^{-3t/2}/\{2p(y)\}$ for all $t\ge0$.
\item $\E(\abs{\beta_1}\given y)<\infty$ and $\E(\beta_1^2\given y)=\infty$. More precisely, $\E(\beta_1^2\mathbf 1\{\abs{\beta_1}\le T\}\given y)\sim\{3/(2\pi^2p(y))\}\log T$ as $T\to\infty$.
\end{enumerate}
The same statements hold for $\beta_2$ by symmetry.
\end{proposition}

\begin{proof}
(i) $K=\{\beta:2\beta_1-\beta_2\ge0,\ 2\beta_2-\beta_1\ge0\}$. The vectors $(1,2)$ and $(2,1)$ each make one constraint active and the other positive, so they span the two extreme rays. The point $(1,1)$ satisfies both constraints strictly, so the separation is complete. Adding the constraints gives $\beta_1+\beta_2\ge0$, and combining $2\beta_1\ge\beta_2\ge\beta_1/2$ gives $\beta_1\ge0$; similarly $\beta_2\ge0$. If $\beta_2=0$, the constraints force $2\beta_1\ge0\ge\beta_1$, so $K_{\{1\}}=\{0\}$, and similarly $K_{\{2\}}=\{0\}$. The only admissible set for $e_1$ is $\{1,2\}$, of cost $4-2=2$, and no set is admissible for $-e_1$ since $\beta_1\ge0$ on $K$.

(ii) The unnormalised marginal density of $\beta_1$ at $b$ is $h(b)=\varphi(b)I(b)$ with $I(b)=\int\varphi(u)\sigma(2b-u)\sigma(2u-b)\,\dd u$. For $b>0$, substituting $u=bv$,
\[
bI(b)=\int_{\R}\frac{b^2}{\pi(1+b^2v^2)}\,\sigma\bigl(b(2-v)\bigr)\,\sigma\bigl(b(2v-1)\bigr)\,\dd v .
\]
As $b\to\infty$ the integrand converges to $(\pi v^2)^{-1}$ for $v\in(1/2,2)$ and to $0$ for $v\notin[1/2,2]$. On $\{\abs{v}\ge1/4\}$ it is bounded by $(\pi v^2)^{-1}$, which is integrable there. On $\{\abs{v}<1/4\}$, $\sigma(b(2v-1))\le e^{b(2v-1)}\le e^{-b/2}$, so the contribution of this set is at most $b^2e^{-b/2}/(2\pi)\to0$. By dominated convergence, $bI(b)\to\pi^{-1}\int_{1/2}^2v^{-2}\dd v=3/(2\pi)$. Since $b^2\varphi(b)\to1/\pi$, we get $b^3h(b)\to3/(2\pi^2)$, and therefore $t^2\int_t^\infty h(b)\,\dd b=t^2\int_t^\infty b^{-3}\{b^3h(b)\}\,\dd b\to3/(4\pi^2)$.

(iii) Since $\sigma(u)\le\min(1,e^u)$, $L(\beta)\le\exp\{-(2\beta_1-\beta_2)_--(2\beta_2-\beta_1)_-\}$. Let $b\le0$ and $u\in\R$. If $u\ge b/2$, then $(2b-u)_-\ge u-2b\ge-\tfrac32b$. If $2b\le u<b/2$, the sum of the two negative parts is $(u-2b)+(b-2u)=-b-u>-\tfrac32 b$. If $u<2b$, then $(2u-b)_-=b-2u>-3b\ge-\tfrac32b$. Hence $L(\beta)\le e^{-3\abs{\beta_1}/2}$ whenever $\beta_1\le0$, and $\post(\beta_1<-t\given y)\le p(y)^{-1}e^{-3t/2}\int_{-\infty}^{-t}\varphi\le e^{-3t/2}/\{2p(y)\}$.

(iv) The first two statements follow from (i) and \cref{thm:main}(c). For the third, write $\bar F(t)=\post(\beta_1>t\given y)$ and $C_1=3/(4\pi^2p(y))$. Then $\E(\beta_1^2\mathbf 1\{0<\beta_1\le T\}\given y)=\int_0^T2t\bar F(t)\,\dd t-T^2\bar F(T)$. By (ii), $T^2\bar F(T)\to C_1$ and $\int_1^T2t\bar F(t)\,\dd t\sim2C_1\log T$, while by (iii) the contribution of negative values of $\beta_1$ is bounded.
\end{proof}

The posterior mean exists, in accordance with \citet{GhoshLiMitra2018}, since neither predictor is a solitary separator. The variance is infinite because the two predictors together separate the data with a two-dimensional cone of coefficients, which is the pair condition of \cref{cor:cauchy}(c). The divergence of the truncated second moment is logarithmic, which is characteristic of the boundary case $\kappa=2$.

\subsection{One predictor with an intercept: the role of the intercept prior and of centring}\label{sec:oneway}

The commonest form of separation involves a single predictor and an intercept. Write $x_i=(1,w_i)$ and $\beta=(\beta_0,\beta_1)$, assume that both outcome classes occur and that $w$ is not constant, and suppose that $w$ separates the classes in the sense that
\[
u:=\max\{w_i:y_i=0\}\ \le\ v:=\min\{w_i:y_i=1\}.
\]
The case in which small values of $w$ go with $y=1$ is reduced to this one by replacing $w$ with $-w$.

\begin{proposition}\label{prop:oneway}
In this setting:
\begin{enumerate}[label=(\roman*)]
\item $K=\{\beta:\beta_1\ge0,\ -v\beta_1\le\beta_0\le-u\beta_1\}$, with $\dim K=2$ if $u<v$ (complete separation) and $\dim K=1$ if $u=v$ (quasi-complete separation).
\item $K_{\{0\}}=\{0\}$, so the intercept is never a solitary separator; the slope is a solitary separator if and only if $u\le0\le v$.
\item Under (F) and (P) with indices $a_0,a_1$, and with $\delta=2-\dim K\in\{0,1\}$,
\[
\kappa^+(e_1)=\begin{cases}a_1,& u\le0\le v,\\ a_0+a_1+\delta,&\text{otherwise,}\end{cases}\qquad\kappa^-(e_1)=\infty,
\]
\[
\kappa^+(e_0)=\begin{cases}a_0+a_1+\delta,&u<0,\\ \infty,&u\ge0,\end{cases}\qquad
\kappa^-(e_0)=\begin{cases}a_0+a_1+\delta,&v>0,\\ \infty,&v\le0.\end{cases}
\]
\item Under (F) and (L) with a light-tailed intercept prior ($0\in J$) and $a_1<\infty$, $\kappa(e_1)=a_1$ if $u\le0\le v$ and $\kappa(e_1)=\infty$ otherwise, and $\kappa(e_0)=\infty$.
\end{enumerate}
\end{proposition}

\begin{proof}
(i) Membership in $K$ requires $\beta_0+\beta_1w_i\ge0$ when $y_i=1$ and $\beta_0+\beta_1w_i\le0$ when $y_i=0$. If $\beta_1>0$ these conditions are $\beta_0\ge-v\beta_1$ and $\beta_0\le-u\beta_1$. If $\beta_1=0$ they force $\beta_0=0$, because both classes occur. If $\beta_1<0$ they require $\max\{w_i:y_i=1\}\le\min\{w_i:y_i=0\}$, which together with $\min\{w_i:y_i=0\}\le u\le v\le\max\{w_i:y_i=1\}$ would make $w$ constant. If $u<v$, the point $(-(u+v)/2,1)$ satisfies all inequalities strictly, so $K$ is two-dimensional; if $u=v$, $K$ is the ray spanned by $(-u,1)$.

(ii) On $\R^{\{0\}}$, $\beta_1=0$ forces $\beta=0$. On $\R^{\{1\}}$, $\beta_0=0$ belongs to $[-v\beta_1,-u\beta_1]$ for some $\beta_1>0$ if and only if $u\le0\le v$.

(iii) The set $\{0\}$ is never admissible. The set $\{1\}$ is admissible for $e_1$ exactly when the slope is a solitary separator, with cost $(1+a_1)-1=a_1$, and it is never admissible for $\pm e_0$, on which $e_0$ vanishes. The set $\{0,1\}$ has cost $2+a_0+a_1-\dim K=a_0+a_1+\delta$. It is admissible for $e_1$ because $K$ contains points with $\beta_1>0$, and not for $-e_1$ because $\beta_1\ge0$ on $K$. It is admissible for $e_0$ if and only if $\beta_0>0$ somewhere on $K$, that is, if and only if $u<0$, and for $-e_0$ if and only if $v>0$. Since $a_1<a_0+a_1+\delta$, the formulae follow.

(iv) With $a_0=\infty$ the set $\{0,1\}$ has infinite cost, and only $\{1\}$ can contribute.
\end{proof}

Several practical conclusions follow. Under independent Cauchy priors on the intercept and the slope, which is the form of the default recommended by \citet{Gelman2008}, complete separation by a single predictor gives $\kappa(e_1)\in\{1,2\}$ and $\kappa(e_0)=2$, because $u<v$ forces $u<0$ or $v>0$. The posterior variances of both coefficients are therefore infinite, wherever the separating threshold lies and whether or not the predictor has been centred. Under quasi-complete separation, $\kappa(e_1)\in\{1,3\}$, so that the mean and variance of the slope exist unless the slope is a solitary separator, but the third moment does not. With a Gaussian intercept prior and a Cauchy slope prior, all posterior moments of the slope exist unless $u\le0\le v$, in which case not even the posterior mean exists.

For a concrete design, take $w=(-1,0.2,0.6,1.5)$ and $y=(0,0,1,1)$, so that $u=0.2$ and $v=0.6$. \Cref{tab:oneway} lists the tail indices under four prior specifications. A Cauchy intercept prior limits the posterior moments of the slope even when the slope itself has a $t_7$ prior.

\begin{table}[t]
\centering
\caption{Posterior tail indices of the slope and intercept in the threshold design $w=(-1,0.2,0.6,1.5)$, $y=(0,0,1,1)$, under independent priors on the intercept and slope (\cref{prop:oneway}, $u=0.2$, $v=0.6$, $\dim K=2$). Moments of order $m$ exist if and only if $m<\kappa$.}
\label{tab:oneway}
\begin{tabular}{@{}llccl@{}}
\toprule
Intercept prior & Slope prior & $\kappa(e_1)$ & $\kappa(e_0)$ & Posterior moments of the slope \\
\midrule
Cauchy & Cauchy & $2$ & $2$ & mean finite, variance infinite \\
Gaussian & Cauchy & $\infty$ & $\infty$ & all orders \\
Cauchy & $t_7$ & $8$ & $8$ & orders $m<8$ \\
$t_7$ & $t_7$ & $14$ & $14$ & orders $m<14$ \\
\bottomrule
\end{tabular}
\end{table}

\Cref{prop:oneway} also clarifies the role of centring, noted by \citet[Remark~2]{GhoshLiMitra2018}. Centring replaces $w$ by $w-c$, which shifts $u$ and $v$ by $-c$ and thereby changes whether $0\in[u,v]$. Here, as in \citet{Gelman2008} and \citet{GhoshLiMitra2018}, the independent priors are assigned to the intercept and slope of the design in use, so that centring changes the joint prior on the model and not only its parametrisation (\cref{sec:spect}). In this sense it can turn a solitary separator into a non-solitary one, restoring the posterior mean, but under Cauchy priors it cannot restore the variance under complete separation, nor the third moment under quasi-complete separation. The following minimal version of their quasi-complete design shows that the tail index $3$ is attained with an explicit constant.

\begin{proposition}\label{prop:centring}
Let $w'=(0,0,1)$, $y=(0,1,1)$, and consider the shifted predictor $w=w'-c$ with an intercept, independent standard Cauchy priors on $\beta_0$ and $\beta_1$, and the logistic link. Write $p_c(y)$ for the marginal likelihood.
\begin{enumerate}[label=(\roman*)]
\item If $c=0$, the slope is a solitary separator, $\kappa(e_1)=1$, and $\E(\abs{\beta_1}\given y)=\infty$.
\item If $c\ne0$, then $\kappa^+(e_1)=3$, $\kappa^-(e_1)=\infty$, and
\[
\lim_{t\to\infty}t^3\,\post(\beta_1>t\given y)=\frac{1}{3\pi^2c^2\,p_c(y)}.
\]
In particular, for every $c\ne0$ the posterior mean and variance of $\beta_1$ exist and the third moment is infinite.
\end{enumerate}
\end{proposition}

\begin{proof}
Here $u=v=-c$, and \cref{prop:oneway} gives the tail indices, with $\dim K=1$. It remains to prove the limit in (ii). With $\omega=\beta_0-c\beta_1$ the likelihood is $\sigma(-\omega)\sigma(\omega)\sigma(\omega+\beta_1)$, and the unnormalised marginal density of $\beta_1$ is
\[
h(b)=\varphi(b)\int_{\R}\varphi(cb+\omega)\,\sigma(\omega)\sigma(-\omega)\sigma(\omega+b)\,\dd\omega .
\]
We claim that $b^2\varphi(cb+\omega)\le4(1+\omega^2)/(\pi c^2)$ for all $b>0$ and $\omega$. Indeed, if $\abs{\omega}\le\abs{c}b/2$ then $\abs{cb+\omega}\ge\abs{c}b/2$; otherwise $b^2<4\omega^2/c^2$. Since $\sigma(\omega)\sigma(-\omega)\le e^{-\abs{\omega}}$, dominated convergence applies, and because $b^2\varphi(cb+\omega)\to(\pi c^2)^{-1}$ and $\sigma(\omega+b)\to1$ pointwise,
\[
b^4h(b)=b^2\varphi(b)\int b^2\varphi(cb+\omega)\sigma(\omega)\sigma(-\omega)\sigma(\omega+b)\,\dd\omega\ \longrightarrow\ \frac{1}{\pi^2c^2}\int_{\R}\sigma(\omega)\sigma(-\omega)\,\dd\omega=\frac{1}{\pi^2c^2},
\]
using $\sigma(\omega)\sigma(-\omega)=\sigma'(\omega)$. Hence $t^3\int_t^\infty h(b)\,\dd b\to1/(3\pi^2c^2)$.
\end{proof}

\subsection{Logarithmic corrections}\label{sec:logs}

When two nested coordinate sets attain the minimum in \eqref{eq:kappa}, the posterior tail can carry a logarithmic factor. This cannot happen when the likelihood is flat on a subspace rather than a cone, since then $\dim(W\cap\R^{S'})-\dim(W\cap\R^{S})\le\abs{S'\setminus S}$ for $S\subseteq S'$ and costs increase strictly along nested sets; for cones, the dimension of a coordinate section can increase by more than the number of added coordinates.

\begin{proposition}\label{prop:logfactor}
Let $d=3$, $y_1=y_2=y_3=1$, with $x_1=(-1,1,1)$, $x_2=(1,-1,1)$, $x_3=(1,1,-2)$ and no intercept, and let $\beta_1,\beta_2,\beta_3$ be independent standard Cauchy. Then:
\begin{enumerate}[label=(\roman*)]
\item $K=\{\beta:\beta_3\ge\abs{\beta_1-\beta_2},\ \beta_1+\beta_2\ge2\beta_3\}$ is three-dimensional, $K_{\{1,2\}}$ is the ray spanned by $(1,1,0)$, and $K_S=\{0\}$ for $S\in\{\{1\},\{2\},\{3\},\{1,3\},\{2,3\}\}$. Hence $\kappa^+(e_1)=3$ is attained by both $\{1,2\}$ and $\{1,2,3\}$, $\kappa^-(e_1)=\infty$, and $\kappa^+(e_3)=3$ is attained only by $\{1,2,3\}$.
\item There are constants $0<c\le C<\infty$ with
\[
c\,t^{-3}\log t\ \le\ \post(\beta_1>t\given y)\ \le\ C\,t^{-3}(\log t)^2\qquad\text{for all } t\ge 64 .
\]
\end{enumerate}
\end{proposition}

\begin{proof}
(i) The three constraints are $\beta_3\ge\beta_1-\beta_2$, $\beta_3\ge\beta_2-\beta_1$ and $\beta_1+\beta_2\ge2\beta_3$. The point $(1,1,1/2)$ satisfies all three strictly. If $\beta_3=0$, the first two force $\beta_1=\beta_2$, and the third then requires $\beta_1\ge0$, so $K_{\{1,2\}}$ is the ray through $(1,1,0)$. If $\beta_2=0$, then $\beta_3\ge\abs{\beta_1}$ and $\beta_1\ge2\beta_3\ge2\abs{\beta_1}$, so $\beta_1=0$ and then $\beta_3=0$; thus $K_{\{1,3\}}=\{0\}$, and $K_{\{2,3\}}=\{0\}$ by symmetry, which also gives $K_{\{1\}}=K_{\{2\}}=K_{\{3\}}=\{0\}$. The costs are $\cost(\{1,2\})=4-1=3$ and $\cost(\{1,2,3\})=6-3=3$. Combining the constraints gives $3\beta_1\ge\beta_2\ge\beta_1/3$, so $\beta_1\ge0$ on $K$.

(ii) The upper bound is \cref{thm:main}(a). For the lower bound, let $t\ge64$ and consider the set $R_t$ of $\beta$ with
\[
t\le\beta_1\le2t,\qquad 1\le\Delta:=\abs{\beta_2-\beta_1}\le\beta_1/8,\qquad \Delta+1\le\beta_3\le2\Delta+2 .
\]
On $R_t$, $z_1^\T\beta=\beta_3-(\beta_1-\beta_2)\ge1$ and $z_2^\T\beta\ge1$, while $z_3^\T\beta=\beta_1+\beta_2-2\beta_3\ge2\beta_1-5\Delta-4\ge\tfrac{11}{8}\beta_1-4>0$. Hence $L(\beta)\ge\sigma(1)^2\sigma(0)$. Moreover $\abs{\beta_1},\abs{\beta_2}\le\tfrac94t$, so $\varphi(\beta_1)\varphi(\beta_2)\ge c_1t^{-4}$, and $\varphi(\beta_3)\ge\{\pi(1+(2\Delta+2)^2)\}^{-1}\ge(17\pi\Delta^2)^{-1}$. For fixed $\beta_1$, the admissible $\beta_2$ form two intervals parametrised by $\Delta\in[1,\beta_1/8]$, and for each $\Delta$ the admissible $\beta_3$ form an interval of length $\Delta+1\ge\Delta$. Therefore
\[
\post(\beta_1>t\given y)\ \ge\ \frac{\sigma(1)^2}{2p(y)}\int_t^{2t}c_1t^{-4}\cdot2\int_1^{\beta_1/8}\frac{\Delta}{17\pi\Delta^2}\,\dd\Delta\,\dd\beta_1\ \ge\ c\,t^{-3}\log(t/8),
\]
and $\log(t/8)\ge\tfrac12\log t$ for $t\ge64$.
\end{proof}

\Cref{prop:logfactor}(ii) leaves a gap of one logarithmic factor between the two bounds, and we have not determined the exact order of the tail. A formal leading-order calculation and the numerical computations of \cref{sec:numerics} both indicate that the lower bound has the correct order. At $\beta_1=b$ the cone restricts $(\beta_2,\beta_3)$ essentially to $\abs{\beta_2-b}\le\beta_3\lesssim b$, where $\varphi(\beta_2)\approx(\pi b^2)^{-1}$, and integrating the length $2\beta_3$ of the $\beta_2$-interval against $\varphi(\beta_3)$ over $1\lesssim\beta_3\lesssim b$ gives $(2/\pi)\log b$. This suggests that $b^4$ times the marginal posterior density of $\beta_1$ at $b$ grows like $\{2/(\pi^3p(y))\}\log b$, which would correspond to $\post(\beta_1>t\given y)\sim\{2/(3\pi^3p(y))\}\,t^{-3}\log t$; the computed density has this slope to about three significant digits, which is the accuracy of the Monte Carlo estimate of $p(y)$ used. We record this as heuristic and numerical evidence, not as a result. By contrast, $b^4$ times the computed marginal density of $\beta_3$, whose index $3$ is attained by a single set, is constant to three significant digits. The computations thus indicate that two coefficients with the same tail index can have tails that differ by a logarithmic factor.

\subsection{Consequences for posterior summaries and Monte Carlo error}\label{sec:consequences}

The results above have direct consequences for the summaries that are routinely reported from a Bayesian logistic regression.

\emph{Posterior means and standard deviations.} Three cases must be distinguished. If $\kappa(\ell)\le1$, then $\E(\abs{\ell^\T\beta}\given y)=\infty$: the posterior mean of $\ell^\T\beta$ does not exist as a finite number, and the posterior variance is undefined. If $1<\kappa(\ell)\le2$, the posterior mean exists but the second absolute moment is infinite, so that the posterior variance is infinite. If $\kappa(\ell)>2$, the mean and the variance are both finite. Whenever $\kappa(\ell)\le2$, the sample standard deviation of posterior draws therefore estimates no finite posterior quantity. For independent draws it diverges almost surely as the number of draws increases, by the strong law of large numbers applied to truncated squared deviations, and it typically does so through occasional large jumps (\cref{fig:running}). Intervals of the form mean $\pm$ two standard deviations then have no interpretation. Posterior quantiles, including the median and equal-tailed credible intervals, are well defined whatever the tail index.

\emph{Monte Carlo error of posterior means.} Suppose that $\kappa(\ell)>1$, so that the posterior mean $\mu$ of $\ell^\T\beta$ exists, and let $\bar X_N$ and $\hat s_N$ denote the sample mean and sample standard deviation of $N$ posterior draws of $\ell^\T\beta$. Consider first independent draws. Then $\bar X_N\to\mu$ almost surely. If $\kappa(\ell)>2$, the classical central limit theorem applies, $\hat s_N$ converges to the posterior standard deviation, and $\hat s_N/\sqrt N$ is the usual consistent standard error. If $\kappa(\ell)\le2$, the posterior variance is infinite, $\sqrt N(\bar X_N-\mu)$ is not bounded in probability, and the Monte Carlo error is of larger order than $N^{-1/2}$; its exact order depends on finer properties of the tail than the index. If $\kappa(\ell)<2$, absolute moments of some order below two are infinite, the posterior distribution of $\ell^\T\beta$ lies outside the domain of attraction of the normal law, and no normalisation of $\bar X_N-\mu$ yields a normal limit. The boundary case is different. If $\post(\abs{\ell^\T\beta}>t\given y)\sim C_1t^{-2}$, as in \cref{prop:fatcone}, the truncated second moment grows like $2C_1\log T$, the distribution belongs to the domain of attraction of the normal law although its variance is infinite, and
\[
\sqrt{\frac{N}{C_1\log N}}\,\bigl(\bar X_N-\mu\bigr)\ \longrightarrow\ N(0,1)\qquad\text{in distribution}
\]
\citep[Chapter~XVII]{Feller1971}. The Monte Carlo error is then of order $\sqrt{\log N/N}$ rather than $N^{-1/2}$. In this case $\hat s_N$ does not converge, since $\hat s_N^2$ grows like $C_1\log N$ in probability, but for the same reason $\hat s_N/\sqrt N$ has the correct order, and the studentised mean $\sqrt N(\bar X_N-\mu)/\hat s_N$ remains asymptotically standard normal \citep{GineGotzeMason1997}. The usual standard error is thus not invalidated at the boundary, although it no longer estimates a fixed multiple of $N^{-1/2}$ and the normal approximation can be expected to improve only slowly; when $\kappa(\ell)<2$ the studentised mean is not asymptotically normal \citep{GineGotzeMason1997}.

For Markov chain Monte Carlo the draws are dependent, and these statements do not transfer directly. The standard sufficient conditions for a central limit theorem for ergodic averages combine a mixing-rate condition with a finite second, or slightly higher, posterior moment of the function being averaged \citep{Jones2004}. When $\kappa(\ell)\le2$ these conditions are not satisfied, so that batch-means and spectral estimates of Monte Carlo standard error are not supported by the available theory. This is the absence of a guarantee, and not a proof that no limit theorem holds for a particular sampler. Convergence diagnostics based on ranks or quantiles \citep{Vehtari2021} do not require finite moments and remain appropriate. \Citet{GhoshLiMitra2018} observed very slowly converging running means and slowly decaying autocorrelations under Cauchy priors in separated data; heavy posterior tails of the kind characterised here are consistent with these observations.

\emph{Prior choice.} The criterion makes explicit how the choice of prior trades robustness against the existence of summaries. Under Student-$t_\nu$ priors all moments of order below $\nu$ always exist (\cref{cor:student}), and replacing a Cauchy intercept prior by a Gaussian one can restore all posterior moments of the slope (\cref{prop:oneway}). Conversely, a single Cauchy coordinate can limit the moments of other coefficients through the sets $S$ in which it appears (\cref{tab:oneway}).

\section{Computation, numerical illustration and an application}\label{sec:computation}

\subsection{Computing the tail index by linear programming}\label{sec:lp}

The tail index depends only on the signed design and the prior indices, so it can be computed before any posterior simulation. For $S\subseteq[d]$ let $A_S\in\R^{n\times\abs{S}}$ be the matrix with rows $z_{i,S}^\T=(z_{ij})_{j\in S}$, so that $K_S$ is identified with $\{b\in\R^{\abs S}:A_Sb\ge0\}$. Write $a_r^\T$ for the rows of $A_S$. A row is an \emph{implicit equality} of $K_S$ if $a_r^\T b=0$ for all $b\in K_S$; let $I_0$ be the set of implicit equalities.

\begin{proposition}\label{prop:lp}
\begin{enumerate}[label=(\alph*)]
\item Consider the linear programme
\begin{equation}\label{eq:lp-dim}
\text{maximise}\ \sum_{r=1}^n\tau_r\quad\text{subject to}\quad A_Sb\ge\tau,\quad0\le\tau_r\le1\ (r\in[n]),\quad b\in\R^{\abs S}\ \text{free}.
\end{equation}
Its optimal value is $n-\abs{I_0}$, and every optimal solution has $\tau_r=0$ for $r\in I_0$ and $\tau_r=1$ for $r\notin I_0$. Moreover $\dim K_S=\abs{S}-\rank(A_{S,I_0})$, where $A_{S,I_0}$ consists of the rows of $A_S$ indexed by $I_0$.
\item $S$ is $\ell$-admissible if and only if the linear programme $\max\{\ell_S^\T b:\ A_Sb\ge0,\ -1\le b\le1\}$ has a positive optimal value, where $\ell_S=(\ell_j)_{j\in S}$. In particular $j\in\supp K_S$ if and only if this holds for $\ell=e_j$ or for $\ell=-e_j$.
\item Assume (F) and (L). For $m>0$, $\E(\abs{\ell^\T\beta}^m\given y)=\infty$ if and only if there is a set $S$ with $\sum_{i\in S}a_i\le m$, $S\cap\supp\ell\ne\emptyset$, $S$ admissible for $\ell$ or $-\ell$, and $\cost(S)\le m$.
\end{enumerate}
\end{proposition}

\begin{proof}
(a) Every feasible $(b,\tau)$ has $A_Sb\ge\tau\ge0$, so $b\in K_S$, and therefore $\tau_r\le a_r^\T b=0$ for $r\in I_0$; hence the value is at most $n-\abs{I_0}$. For each $r\notin I_0$ there is $b^{(r)}\in K_S$ with $a_r^\T b^{(r)}\ge1$, after scaling. The sum $\bar b=\sum_{r\notin I_0}b^{(r)}$ lies in $K_S$ and satisfies $a_r^\T\bar b\ge1$ for every $r\notin I_0$, because all summands are nonnegative on every row. Thus $(\bar b,\mathbf 1_{I_0^c})$ is feasible with value $n-\abs{I_0}$, which is therefore the optimum, and any optimal solution must have $\tau_r=1$ for all $r\notin I_0$. For the dimension, $K_S\subseteq\Lambda:=\{b:A_{S,I_0}b=0\}$. Conversely, the rows not in $I_0$ are strictly positive at $\bar b$, so $\bar b+h\in K_S$ for every $h\in\Lambda$ of sufficiently small norm. Hence $K_S$ contains a ball of the subspace $\Lambda$, and $\dim K_S=\dim\Lambda=\abs{S}-\rank(A_{S,I_0})$; compare \citet{Schrijver1986}. (b) holds because $K_S$ is a cone, so a direction with $\ell^\T b>0$ can be rescaled into the box. (c) restates \cref{thm:light}(c) using \cref{lem:cost}(i).
\end{proof}

\begin{algorithm}[t]
\caption{Moment diagnostic for a linear functional}\label{alg:diagnostic}
\KwIn{signed design $Z\in\R^{n\times d}$, prior indices $a\in(0,\infty]^d$, functional $\ell\in\R^d$, order $m>0$}
\KwOut{whether $\E(\abs{\ell^\T\beta}^m\given y)<\infty$, and a witness set $S$ if not}
\ForEach{nonempty $S\subseteq[d]$ with $\sum_{i\in S}a_i\le m$ and $S\cap\supp\ell\ne\emptyset$}{
  \If{$S$ is admissible for $\ell$ or $-\ell$ (\cref{prop:lp}(b))}{
    compute $\dim K_S$ by the linear programme \eqref{eq:lp-dim}\;
    \If{$\sum_{i\in S}(1+a_i)-\dim K_S\le m$}{\Return{infinite, with witness $S$}}
  }
}
\Return{finite}
\end{algorithm}

\Cref{alg:diagnostic} implements \cref{prop:lp}(c). The filter $\sum_{i\in S}a_i\le m$ is exact, by \cref{lem:cost}(i), and coordinates with light-tailed priors are excluded automatically. Each set examined requires at most three linear programmes with $n$ constraints and at most $\abs{S}+n$ variables. For a single coefficient, $\ell=e_j$, only sets containing $j$ need be examined. Under Cauchy priors the filter reduces to $\abs{S}\le\lfloor m\rfloor$; deciding whether the posterior variance of $\beta_j$ is finite requires the $d$ sets $\{j\}$ and $\{j,k\}$, and doing so for all coefficients requires $O(d^2)$ small linear programmes. For sets with $\abs{S}\le2$, full dimensionality of $K_S$ can be decided without a linear programme: $\dim K_S=\abs{S}$ if and only if the nonzero rows of $A_S$ lie in an open half-space, which for $\abs{S}=2$ is an intersection of angular intervals computable in $O(n)$ operations. This is all that the variance criterion of \cref{cor:cauchy}(c) requires. The test does not distinguish $\dim K_S=1$ from $\dim K_S=0$ when $\abs{S}=2$, nor does it decide admissibility for a general $\ell$; for these the linear programmes of \cref{prop:lp} are used. For fixed order $m$ and Cauchy priors the number of sets is $O(d^{\lfloor m\rfloor})$, so the diagnostic requires a number of linear programmes that is polynomial in $d$, each with a number of variables and constraints that is polynomial in $n$ and $d$. For a design with rational entries, each programme can be solved exactly in time polynomial in the bit length of the input \citep{Schrijver1986}, and the diagnostic is then polynomial in the usual bit model of computation. This is a statement about exact arithmetic. Floating-point solvers return approximate solutions without such a guarantee, and the classification of implicit equalities then depends on tolerances, as discussed below. Computing $\kappa(\ell)$ itself, rather than deciding a fixed order, may require examining all $2^d-1$ sets in the worst case.

Two implementation details matter. First, the vector $b$ in \eqref{eq:lp-dim} must be unconstrained: if $b$ is restricted to a bounded box, the optimal value may fall below $n-\abs{I_0}$ and rows that are not implicit equalities may be misclassified. Second, the classification of implicit equalities by a fixed absolute tolerance is not scale invariant; for integer or rational designs exact rational arithmetic is preferable, and otherwise tolerances should be scaled with the data. The diagnostic is related to, but distinct from, linear-programming methods for detecting separation \citep{Konis2007}: those methods decide whether $K\ne\{0\}$, whereas the moment diagnostic determines which posterior moments survive the separation that is present.

\subsection{Numerical illustration}\label{sec:numerics}

We illustrate the results on the examples of \cref{sec:examples}. Applied to these examples, \cref{alg:diagnostic} returns the tail indices derived analytically above, with the minimising sets identified in \cref{prop:fatcone,prop:oneway,prop:centring,prop:logfactor}.

\begin{figure}[t]
\centering
\includegraphics[width=\textwidth]{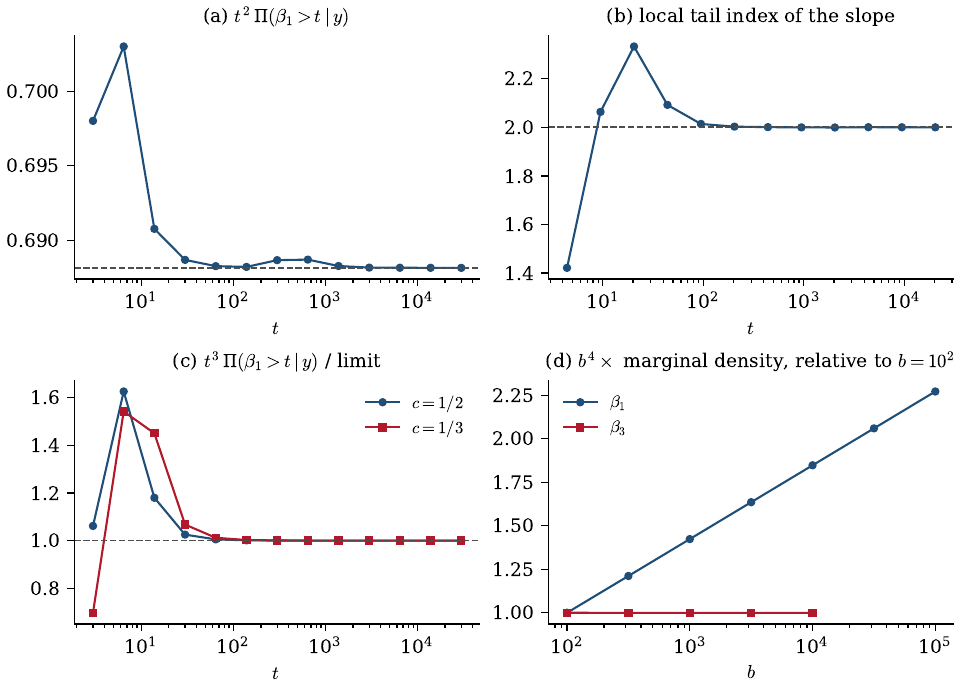}
\caption{Tail quantities computed by quadrature. (a) $t^2\post(\beta_1>t\given y)$ for the completely separated design of \cref{prop:fatcone}; dashed line, the limit $3/\{4\pi^2p(y)\}$. (b) Local tail index of the slope in the threshold design of \cref{tab:oneway} under Cauchy priors on intercept and slope; dashed line, the value $\kappa=2$. (c) $t^3\post(\beta_1>t\given y)$ divided by its limit in \cref{prop:centring}, for $c=1/2$ and $c=1/3$. (d) $b^4$ times the marginal posterior density of $\beta_1$ and of $\beta_3$ in the design of \cref{prop:logfactor}, each divided by its value at $b=10^2$; both coefficients have tail index $3$, but only $\beta_1$ carries a logarithmic factor.}
\label{fig:tails}
\end{figure}

\Cref{fig:tails} reports tail quantities computed by deterministic adaptive quadrature. In panel~(a), $t^2\post(\beta_1>t\given y)$ for the design of \cref{prop:fatcone} converges to $3/\{4\pi^2p(y)\}=0.68817$ (with $p(y)=0.110425$); at $t=3\times10^4$ the computed value is $0.68817$. Panel~(b) shows local log-log slopes of the upper tail of the slope in the threshold design of \cref{tab:oneway}, under standard Cauchy priors on intercept and slope; they converge to the predicted index $2$, with values $2.0003$ and $2.0000$ over the last two intervals. Panel~(c) shows $t^3\post(\beta_1>t\given y)$, normalised by the limit in \cref{prop:centring}, for the shifts $c=1/2$ (the midpoint) and $c=1/3$ (the sample mean); both ratios converge to one, and agree with it to six significant digits at $t=3\times10^4$. Panel~(d) shows, for the design of \cref{prop:logfactor}, $b^4$ times the marginal posterior density of $\beta_1$ and of $\beta_3$. For $\beta_1$ the increments per decade of $b$ are $4.3923$, $4.4045$, $4.4056$, $4.4061$, $4.4060$ and $4.4060$, against the value $(2/\pi^3)\ln10/p(y)=4.406$ suggested by the heuristic computation in \cref{sec:logs}; for $\beta_3$ the values remain between $0.7142$ and $0.7146$. The marginal likelihood in panel~(d) was estimated as $p(y)=0.03371$ by averaging the likelihood over $2\times10^7$ prior draws; it affects only the vertical scale.

\begin{figure}[t]
\centering
\includegraphics[width=\textwidth]{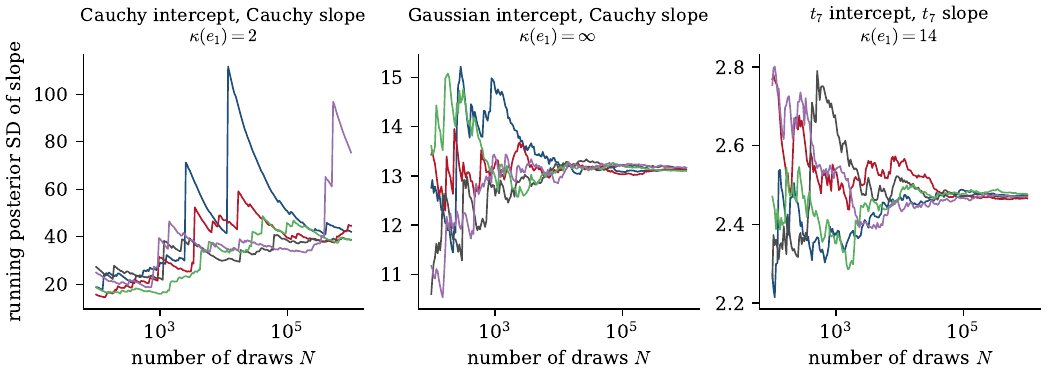}
\caption{Running sample standard deviation of the slope over $10^6$ exact posterior draws, five independent sequences per panel, for the threshold design $w=(-1,0.2,0.6,1.5)$, $y=(0,0,1,1)$. Prior scales are $10$ (intercept) and $2.5$ (slope). Left: Cauchy priors on both coefficients, for which the posterior variance of the slope is infinite. Middle: Gaussian intercept prior and Cauchy slope prior. Right: $t_7$ priors on both coefficients.}
\label{fig:running}
\end{figure}

\Cref{fig:running} illustrates the consequences for posterior summaries in the threshold design $w=(-1,0.2,0.6,1.5)$, $y=(0,0,1,1)$, with prior scales $10$ for the intercept and $2.5$ for the slope as recommended by \citet{Gelman2008}. Because $0<L\le1$, drawing $\beta$ from the prior and accepting it with probability $L(\beta)$ produces independent draws from the exact posterior; the acceptance rates were $0.025$, $0.031$ and $0.019$ for the three prior specifications. For each specification we generated five independent sequences of $10^6$ posterior draws and plotted the running sample standard deviation of the slope. Under Cauchy priors on both coefficients, for which $\kappa(e_1)=2$, the running standard deviation keeps drifting and jumping, and its final values range from $38.6$ to $75.5$ across the five sequences. With a Gaussian intercept prior ($\kappa(e_1)=\infty$) the final values lie between $13.10$ and $13.17$, and with $t_7$ priors ($\kappa(e_1)=14$) between $2.466$ and $2.477$. Quantile summaries are unaffected by the infinite variance: under the all-Cauchy specification the posterior median of the slope lies between $7.07$ and $7.10$ in all five sequences, and the endpoints of the central $95\%$ interval lie between $0.353$ and $0.363$ and between $76.19$ and $76.64$.

\subsection{An application: the SPECT heart data}\label{sec:spect}

We apply the criterion to the data on which \citet[Section~5.1]{GhoshLiMitra2018} illustrated their theorem on posterior means. The SPECT heart data \citep{KurganEtAl2001,SPECTdata} record, for each patient, a binary overall diagnosis $y_i$ and $22$ binary features $F_1,\dots,F_{22}$ derived from cardiac tomographic images. The full data set has $267$ records. As in \citet{GhoshLiMitra2018}, we analyse only the training set of $n=80$ records defined by \citet{KurganEtAl2001}, in which $40$ outcomes are coded $1$ and $40$ are coded $0$; the remaining $187$ records form the test set and are not used. We fit all $22$ features with an intercept, so that $d=23$, and no training record or variable is removed. Every statement below refers to this training set, and the separation geometry is specific to it: when the test records are added, the separation cone in the original coding reduces to the two-dimensional cone spanned by $e_{17}$ and $e_{18}$, and the sections involving other features described below disappear. Because the design is binary, every dimension and every admissibility statement below was certified in exact rational arithmetic; the linear programmes of \cref{prop:lp} served only to propose the certificates, and the results were confirmed by an independent enumeration of the extreme rays of $K$.

\paragraph{Two prior specifications.}
Let $x_{ij}\in\{0,1\}$ denote the value of $F_j$ for record $i$ and $\bar x_j$ its mean over the $80$ records. The linear predictor can be written in the original coding or in the centred coding,
\[
\eta_i=\beta_0+\sum_{j=1}^{22}\beta_jx_{ij}=\alpha_0+\sum_{j=1}^{22}\alpha_j(x_{ij}-\bar x_j),\qquad \alpha_j=\beta_j\ (j\ge1),\quad \alpha_0=\beta_0+\sum_{j=1}^{22}\bar x_j\beta_j .
\]
The two codings describe the same family of models, and the slopes are the same quantities in both. We consider two priors on this family. Under specification~O the coefficients $\beta_0,\dots,\beta_{22}$ of the original coding are independent Cauchy variables. Under specification~C the coefficients $\alpha_0,\dots,\alpha_{22}$ of the centred coding are independent Cauchy variables; this is the form of the default prior of \citet{Gelman2008}, who centre binary inputs, and it is the specification analysed by \citet{GhoshLiMitra2018}. For definiteness the locations are zero and the scales are $10$ for the intercept and $2.5$ for the slopes, as in those papers, although by \cref{rem:invariance} the tail indices are the same for all locations and scales. Specifications O and C are different priors on the same model, and not one prior written in two coordinate systems: the slopes have the same Cauchy marginal distributions under both, but under~C the intercept of the original coding, $\beta_0=\alpha_0-\sum_j\bar x_j\alpha_j$, is dependent on the slopes. \Cref{thm:main} applies to each specification in the coordinates in which its prior is a product, with the cone $K$ computed from the corresponding design. The differences between the two halves of \cref{tab:spect} are therefore the effect of a change of prior. Under a fixed prior, the posterior distribution of a given quantity, and hence the existence of its moments, would not depend on the coding.

\paragraph{Separation geometry.}
The training data are quasi-completely separated: $K\ne\{0\}$, and no direction separates the two classes strictly. In the original coding $K$ is a pointed cone of dimension five, contained in the coordinate subspace of the nine features $F_1$, $F_3$, $F_8$, $F_9$, $F_{10}$, $F_{14}$, $F_{15}$, $F_{17}$ and $F_{18}$; the intercept and the other $13$ slopes vanish on $K$. With $w=-e_3+e_8-e_9+e_{14}$ and $u=-e_1+e_{10}$, its nine extreme rays are spanned by
\begin{gather*}
e_{17},\quad e_{18},\quad w+e_{17},\quad w+e_{18},\quad w+e_{15}+e_{17},\quad w+e_{15}+e_{18},\\
w+u+e_{18},\quad w+u+e_{15}+e_{17},\quad w+u+e_{15}+e_{18}.
\end{gather*}
The features $F_{17}$ and $F_{18}$ take the value $1$ in $8$ and $6$ records respectively, all with $y_i=1$, so that both are solitary separators; these are the two solitary separators identified by \citet{GhoshLiMitra2018}. Few coordinate sections matter. Of the $511$ nonempty subsets $S$ of the nine coordinates, only $14$ satisfy $\supp K_S=S$, and by \cref{lem:cost}(ii) the minimum in \eqref{eq:kappa} is attained among these. In the centred coding the cone is the image of the one above under the map $\beta\mapsto\alpha$. Each extreme ray $v$ acquires the intercept component $\sum_j\bar x_jv_j$, which is positive for all nine rays; for instance $e_{17}$ becomes $e_{17}+\tfrac1{10}e_0$, since $\bar x_{17}=1/10$. The $14$ sections are those of the original coding with the intercept adjoined, their dimensions are unchanged, and there is no solitary separator.

\begin{table}[H]
\centering
\caption{Posterior tail indices $\kappa(e_j)$ for the SPECT training data ($n=80$, $d=23$) under independent Cauchy and Student-$t_7$ priors on the coefficients of the original $0/1$ coding (specification~O) and of the centred coding (specification~C). For each finite entry, one tail has the index shown and the other has index $\infty$; the sign of the heavy tail is given in the second column. The last column gives a minimising set $S$ for specification~O and $\dim K_S$; under~C the minimising set is the same with the intercept adjoined. The absolute moment of order $m$ is finite if and only if $m<\kappa$.}
\label{tab:spect}
\small\setlength{\tabcolsep}{4pt}
\begin{tabular}{@{}lccccccl@{}}
\toprule
 & & \multicolumn{2}{c}{Specification O} & \multicolumn{2}{c}{Specification C} & \\
\cmidrule(lr){3-4}\cmidrule(lr){5-6}
Coefficient & Tail & Cauchy & $t_7$ & Cauchy & $t_7$ & Minimising $S$ under O ($\dim K_S$) \\
\midrule
$F_{17}$, $F_{18}$ & $+$ & $1$ & $7$ & $3$ & $15$ & $\{F_{17}\}$, $\{F_{18}\}$ ($1$) \\
$F_8$, $F_{14}$ & $+$ & $8$ & $38$ & $10$ & $46$ & $\{F_3,F_8,F_9,F_{14},F_{17}\}$ ($2$) \\
$F_3$, $F_9$ & $-$ & $8$ & $38$ & $10$ & $46$ & $\{F_3,F_8,F_9,F_{14},F_{17}\}$ ($2$) \\
$F_{15}$ & $+$ & $9$ & $45$ & $11$ & $53$ & $\{F_3,F_8,F_9,F_{14},F_{15},F_{17}\}$ ($3$) \\
$F_{10}$ & $+$ & $11$ & $53$ & $13$ & $61$ & $\{F_1,F_3,F_8,F_9,F_{10},F_{14},F_{18}\}$ ($3$) \\
$F_1$ & $-$ & $11$ & $53$ & $13$ & $61$ & $\{F_1,F_3,F_8,F_9,F_{10},F_{14},F_{18}\}$ ($3$) \\
Intercept & $+$ & $\infty$ & $\infty$ & $3$ & $15$ & --- \\
Other $13$ features & & $\infty$ & $\infty$ & $\infty$ & $\infty$ & --- \\
\bottomrule
\end{tabular}
\end{table}

\paragraph{Tail indices and moments.}
\Cref{tab:spect} gives the tail indices of the individual coefficients. The posterior is proper under every specification considered. Under specification~O with Cauchy priors, $\kappa(e_{17})=\kappa(e_{18})=1$, so that the posterior means of these two coefficients do not exist; this is the conclusion of \citet[Theorem~1]{GhoshLiMitra2018}. The remaining rows are not accessible to a first-moment criterion. For $F_8$, the cheapest section whose support contains $F_8$ is $S=\{F_3,F_8,F_9,F_{14},F_{17}\}$, or the same set with $F_{18}$ in place of $F_{17}$. On it $K_S$ is the two-dimensional cone spanned by $e_{17}$ and $w+e_{17}$, and $\cost(S)=2\cdot5-2=8$. Hence the posterior moments of $\beta_8$ of order less than $8$ are finite and the absolute moment of order $8$ is infinite, and the same holds for $\beta_3$, $\beta_9$ and $\beta_{14}$. The extreme ray $w+e_{17}$, considered alone, would suggest the exponent $2\cdot5-1=9$; the section is cheaper because it also contains $e_{17}$. For $F_{15}$ the minimising section is three-dimensional and has six coordinates, which gives the index $9$. For $F_1$ and $F_{10}$ it is three-dimensional with seven coordinates, which gives $11$, and it involves $F_{18}$ but not $F_{17}$: although the two solitary separators enter the first four rows of the table symmetrically, $w+u+e_{17}$ does not belong to $K$. For each coefficient with a finite tail index, exactly one of the two tails is polynomially heavy, with the sign shown in \cref{tab:spect}, and the opposite tail decays faster than any power. For the intercept and the other $13$ slopes both tails decay faster than any power, so that these coefficients have posterior moments of all orders.

Under specification~C every section contains the intercept, and each cost increases by $2$, the cost of one additional Cauchy coordinate with no gain in dimension. The indices become $3$, $10$, $11$ and $13$, and the intercept $\alpha_0$ itself has index $3$. For $F_{17}$ and $F_{18}$ the posterior mean and variance are therefore finite and the third absolute moment is infinite. \citet{GhoshLiMitra2018} observed that there are no solitary separators after centring, so that all posterior means exist in their analysis; \cref{tab:spect} adds that all posterior variances exist as well, and identifies the order at which the moments of each coefficient cease to exist. The contrast between the indices $1$ and $3$ of the same coefficient $\beta_{17}=\alpha_{17}$ can be read directly from the two priors. Along the ray $e_{17}$ of the original coding, $\beta_{17}$ is large and $\beta_0$ is bounded. Under~O this costs one Cauchy factor. Under~C the same direction requires $\alpha_0=\beta_0+\sum_j\bar x_j\beta_j$ to be large together with $\alpha_{17}$, since $\bar x_{17}>0$, and so costs two Cauchy factors along a single ray, which gives $2\cdot2-1=3$.

Two linear functionals illustrate \cref{rem:predictor}. The log-odds $x_i^\T\beta$ of a record in which $F_{17}$ is present has upper tail index $1$ under~O and $3$ under~C, and lower tail index $\infty$ under both. The contrast $\beta_8-\beta_{14}$ vanishes identically on $K$, so that it has posterior moments of all orders under both specifications, although each of the two coefficients has a finite tail index.

Under Student-$t_7$ priors, which \citet{GhoshLiMitra2018} considered as a compromise between Cauchy and Gaussian priors, the indices range from $7$ to $61$ (\cref{tab:spect}), and all moments of order less than $7$ exist under either specification. Finally, the intercept prior acts differently in the two specifications. Under~C every admissible set contains the intercept, so that replacing the Cauchy prior of $\alpha_0$ by a light-tailed one makes all posterior moments of all coefficients finite (\cref{thm:light}). Under~O the intercept does not belong to $\supp K$, and its prior has no effect on the tail indices.

\section{Discussion}\label{sec:discussion}

Separation is common in small samples, with rare outcomes and with many or sparse predictors, and the default priors proposed for this situation are often heavy-tailed. We have shown that, for independent priors with polynomial tails, the existence of every posterior moment of every linear functional is decided by a single combinatorial quantity, the minimal cost $\sum_{i\in S}(1+a_i)-\dim(K\cap\R^S)$ over coordinate sections of the separation cone. Three features of the answer seem worth emphasising. First, the posterior mean, which was the focus of earlier work, is the least demanding summary: under Cauchy priors it is lost only through solitary separators, whereas the variance is lost through separating pairs and higher moments through larger sets. Second, the relevant geometry is that of coordinate sections, which reflects the independence of the prior: neither $\dim K$ nor the extreme rays of $K$ suffice, as the SPECT analysis of \cref{sec:spect} shows. Third, the prior on the intercept, which is rarely the object of interest, can determine whether the posterior variances of all coefficients exist.

These findings bear on prior specification, on the choice of posterior summaries and on the assessment of Monte Carlo error. For practice, we suggest that when separation is detected and heavy-tailed priors are used, the diagnostic of \cref{sec:lp} be run for the quantities that are to be summarised. A posterior mean is well defined whenever $\kappa(\ell)>1$ and may then be reported; a finite posterior standard deviation requires $\kappa(\ell)>2$. In the intermediate range $1<\kappa(\ell)\le2$ the mean exists, but its Monte Carlo estimate converges more slowly than $N^{-1/2}$ and, except for independent draws in boundary cases such as $\post(\abs{\ell^\T\beta}>t\given y)\sim C_1t^{-2}$, cannot be accompanied by a conventional standard error (\cref{sec:consequences}); posterior medians and quantile-based intervals, which are available whatever the tail index, are then the more dependable summaries, together with quantile-based convergence diagnostics. Where moments are needed, Student-$t_\nu$ priors guarantee all moments of order below $\nu$, and light-tailed priors on selected coordinates, notably the intercept, can remove the problem altogether. The tail indices are properties of the prior specification as a whole. Assigning the same coordinatewise priors to the coefficients of centred rather than original predictors defines a different joint prior, and, as in \cref{sec:spect}, it can change which moments exist. Because the indices depend only on the signed design and the prior indices, all of this can be established before any posterior simulation is run.

\subsection{Scope of the assumptions}

The assumptions (F) and (P) are not merely technical. The following two examples, both with a single coefficient and a single observation $x_1=1$, $y_1=1$, so that $K=[0,\infty)$, show what can fail without them.

\begin{example}[Polynomially decaying links]\label{ex:cauchit}
With a standard Cauchy prior and the Cauchit link $F(u)=\tfrac12+\pi^{-1}\arctan u$, the formula \eqref{eq:kappa} gives $\kappa^-(e_1)=\infty$. However, $F(u)=\pi^{-1}\arctan(1/\abs{u})\sim(\pi\abs{u})^{-1}$ as $u\to-\infty$, so the posterior density is asymptotic to $\{\pi^2p(y)\}^{-1}\abs{\beta}^{-3}$ and $\post(\beta<-t\given y)\sim\{2\pi^2p(y)\}^{-1}t^{-2}$. Links with polynomial tails act as additional polynomial factors in the integrand, and their indices would have to enter the cost; we do not pursue this extension.
\end{example}

\begin{example}[Slowly varying prior factors]\label{ex:slowvar}
Let $\pi(u)\propto(1+\abs{u})^{-2}\log^{-2}(e+\abs{u})$ and use the logistic link. The predictor is a solitary separator, and since $\sigma(\beta)\to1$ as $\beta\to\infty$, the posterior upper tail is of order $t^{-1}\log^{-2}t$, so that the logarithmic tail index is $1$. Nevertheless $\int^\infty t\,\pi(t)\,\dd t<\infty$ and the posterior mean is finite. We expect the logarithmic tail index of \cref{thm:main}(b) to be insensitive to slowly varying factors in the prior, but the example shows that the behaviour at the boundary order $m=\kappa(\ell)$ in \cref{thm:main}(c) depends on them; the characterisation of the boundary case relies on the pure power bounds in (P).
\end{example}

Several extensions are natural but are not covered by the results proved here; we record them as directions for future work.

\emph{Asymmetric and one-sided priors.} If the prior of $\beta_i$ has different polynomial indices $a_i^+$ and $a_i^-$ in its two tails, or is supported on a half-line, the argument of \cref{sec:proofs} suggests that the cost should be refined to $\sum_{i\in S}(1+a_i^{\epsilon_i})-\dim(K_S\cap O_\epsilon)$, minimised over coordinate sets $S$ and sign patterns $\epsilon$, where $O_\epsilon$ is the closed orthant with signs $\epsilon$. The upper bound transfers because the chambers of \cref{lem:triangulation} refine the orthants. The lower bound requires the test region of \cref{prop:lower} to be placed inside the orthant $O_\epsilon$ and, for one-sided priors, the perturbation $w$ to be restricted to the support. We have not written out the details.

\emph{Dependent priors.} Independence is what makes coordinate sections appear. For a multivariate Student-$t_\nu$ prior the density is of order $(1+\norm{\beta})^{-(\nu+d)}$, and the same heuristic as in \cref{rem:interpretation} suggests the following.

\begin{conjecture}\label{conj:elliptical}
Under (F) and a multivariate Student-$t_\nu$ prior with any location and positive definite scale matrix, $\kappa^+(\ell)=\nu+d-\dim K$ whenever $\ell^\T v>0$ for some $v\in K$, and $\kappa^+(\ell)=\infty$ otherwise.
\end{conjecture}

For the multivariate Cauchy prior under complete separation the conjecture gives $\kappa=1$, so that no posterior means exist, in agreement with Theorem~3 of \citet{GhoshLiMitra2018}; under quasi-complete separation it would give $\kappa\ge2$, a case that they left open. The power-counting approach of \cref{sec:proofs} applies with the single factor $(1+\max_k\lambda_k)^{-(\nu+d)}$ in place of the product over coordinates, but the argument has not been carried out in full.

\emph{Shrinkage and hierarchical priors.} Global--local priors such as the horseshoe \citep{CarvalhoPolsonScott2010}, and priors with unknown scales under hyperpriors such as the half-Cauchy \citep{PolsonScott2012}, are not covered. The horseshoe density is unbounded at the origin, which violates the upper bound in \eqref{eq:prior-bounds}, and integrating out a shared scale produces a dependent joint prior, for which the coordinate-section geometry need not survive. The tails of such posteriors under separation remain to be determined.

\emph{Exact asymptotics.} \Cref{thm:main} gives the tail index and two-sided bounds that differ by a power of $\log t$. It does not give the exact order of the tail, and under (P) alone no exact asymptotic equivalent holds in general: with a single coefficient and a single observation, as in the examples above, the posterior upper tail is asymptotic to $p(y)^{-1}$ times the prior tail, which under (P) may oscillate between two multiples of $t^{-a_1}$. The natural question therefore requires a stronger hypothesis. Suppose that each prior density is asymptotically a pure power, $\pi_i(u)\sim c_i^{\pm}\abs{u}^{-(1+a_i)}$ as $u\to\pm\infty$ with $c_i^\pm>0$, as for Cauchy and Student-$t$ priors. Is it then true that
\[
\post(\ell^\T\beta>t\given y)\sim C\,t^{-\kappa^+(\ell)}(\log t)^q ,
\]
where $q$ is one less than the maximal length of a chain of nested $\ell$-admissible minimising coordinate sets? We leave this question open, and the evidence for it should be stated precisely. Exact asymptotic equivalents with $q=0$ are proved in \cref{prop:fatcone,prop:centring}, where the minimising set is unique. In \cref{prop:logfactor}, where two nested sets attain the minimum, only the bounds $c\,t^{-3}\log t$ and $C\,t^{-3}(\log t)^2$ are proved; the value $q=1$ is supported there by a heuristic calculation and by numerical computation (\cref{sec:logs,sec:numerics}), not by proof. Mellin-transform methods for Euler integrals \citep{BerkeschForsgardPassare2014}, in which logarithmic factors arise from coalescing poles, and the theory of Newton polyhedra for oscillatory and Laplace-type integrals \citep{ArnoldGuseinZadeVarchenko1988}, offer natural routes.

\emph{Other models.} The reduction from the likelihood to a neighbourhood of a recession cone is not specific to binary regression. Multinomial and ordinal regression \citep[compare][]{SpeckmanLeeSun2009}, and other generalised linear models whose likelihood is flat along a polyhedral cone, should be amenable to the same analysis.

\begin{acks}[Declaration of generative AI use]
During the preparation of this manuscript, generative AI tools were used to assist with manuscript drafting, language editing, computational implementation and consistency checking. The authors reviewed the resulting material and take full responsibility for the scientific content, mathematical results, computational analyses and final manuscript.
\end{acks}

\begin{supplement}
\stitle{Code and data for the numerical illustrations and the SPECT analysis}
\sdescription{Python code that reproduces every figure, table and numerical value reported in the paper, including the moment diagnostic of \cref{alg:diagnostic}, the exact rational certification of the SPECT separation geometry, and the SPECT heart data files (UCI Machine Learning Repository, CC BY 4.0), with instructions.}
\end{supplement}

\bibliographystyle{ba2}
\begingroup\catcode`\_=12 \bibliography{references}\endgroup

@article{AlbertAnderson1984,
  author  = {Albert, A. and Anderson, J. A.},
  title   = {On the Existence of Maximum Likelihood Estimates in Logistic Regression Models},
  journal = {Biometrika},
  volume  = {71},
  number  = {1},
  pages   = {1--10},
  year    = {1984},
  doi     = {10.1093/biomet/71.1.1}
}

@article{SantnerDuffy1986,
  author  = {Santner, Thomas J. and Duffy, Diane E.},
  title   = {A Note on {A}. {A}lbert and {J}. {A}. {A}nderson's Conditions for the Existence of Maximum Likelihood Estimates in Logistic Regression Models},
  journal = {Biometrika},
  volume  = {73},
  number  = {3},
  pages   = {755--758},
  year    = {1986},
  doi     = {10.1093/biomet/73.3.755}
}

@article{Firth1993,
  author  = {Firth, David},
  title   = {Bias Reduction of Maximum Likelihood Estimates},
  journal = {Biometrika},
  volume  = {80},
  number  = {1},
  pages   = {27--38},
  year    = {1993},
  doi     = {10.1093/biomet/80.1.27}
}

@article{HeinzeSchemper2002,
  author  = {Heinze, Georg and Schemper, Michael},
  title   = {A Solution to the Problem of Separation in Logistic Regression},
  journal = {Statistics in Medicine},
  volume  = {21},
  number  = {16},
  pages   = {2409--2419},
  year    = {2002},
  doi     = {10.1002/sim.1047}
}

@article{KosmidisFirth2021,
  author  = {Kosmidis, Ioannis and Firth, David},
  title   = {Jeffreys-Prior Penalty, Finiteness and Shrinkage in Binomial-Response Generalized Linear Models},
  journal = {Biometrika},
  volume  = {108},
  number  = {1},
  pages   = {71--82},
  year    = {2021},
  doi     = {10.1093/biomet/asaa052}
}

@phdthesis{Konis2007,
  author  = {Konis, Kjell},
  title   = {Linear Programming Algorithms for Detecting Separated Data in Binary Logistic Regression Models},
  school  = {University of Oxford},
  year    = {2007},
  url     = {https://ora.ox.ac.uk/objects/uuid:8f9ee0d0-d78e-4101-9ab4-f9cbceed2a2a}
}

@article{Rainey2016,
  author  = {Rainey, Carlisle},
  title   = {Dealing with Separation in Logistic Regression Models},
  journal = {Political Analysis},
  volume  = {24},
  number  = {3},
  pages   = {339--355},
  year    = {2016},
  doi     = {10.1093/pan/mpw014}
}

@article{Gelman2008,
  author  = {Gelman, Andrew and Jakulin, Aleks and Pittau, Maria Grazia and Su, Yu-Sung},
  title   = {A Weakly Informative Default Prior Distribution for Logistic and Other Regression Models},
  journal = {The Annals of Applied Statistics},
  volume  = {2},
  number  = {4},
  pages   = {1360--1383},
  year    = {2008},
  doi     = {10.1214/08-AOAS191}
}

@article{GhoshLiMitra2018,
  author  = {Ghosh, Joyee and Li, Yingbo and Mitra, Robin},
  title   = {On the Use of {C}auchy Prior Distributions for {B}ayesian Logistic Regression},
  journal = {Bayesian Analysis},
  volume  = {13},
  number  = {2},
  pages   = {359--383},
  year    = {2018},
  doi     = {10.1214/17-BA1051}
}

@article{PhamPham2021,
  author  = {Pham, Huong T. T. and Pham, Hoa},
  title   = {On the Existence of Posterior Mean for {B}ayesian Logistic Regression},
  journal = {Monte Carlo Methods and Applications},
  volume  = {27},
  number  = {3},
  pages   = {277--288},
  year    = {2021},
  doi     = {10.1515/mcma-2021-2089}
}

@article{Ghosh2019,
  author  = {Ghosh, Joyee},
  title   = {{C}auchy and Other Shrinkage Priors for Logistic Regression in the Presence of Separation},
  journal = {WIREs Computational Statistics},
  volume  = {11},
  number  = {6},
  pages   = {e1478},
  year    = {2019},
  doi     = {10.1002/wics.1478}
}

@article{Astutik2025,
  author  = {Astutik, Suci and Lusiana, Evellin Dewi and {Nurjannah} and Sambah, Abu Bakar},
  title   = {{B}ayesian Generalized Dissimilarity Model: The Posterior Mean Existence and Its Implementation on the Community Ecology Analysis},
  journal = {Advanced Mathematical Models \& Applications},
  volume  = {10},
  number  = {1},
  pages   = {160--173},
  year    = {2025},
  doi     = {10.62476/amma101160}
}

@article{ChenShao2001,
  author  = {Chen, Ming-Hui and Shao, Qi-Man},
  title   = {Propriety of Posterior Distribution for Dichotomous Quantal Response Models},
  journal = {Proceedings of the American Mathematical Society},
  volume  = {129},
  number  = {1},
  pages   = {293--302},
  year    = {2001},
  doi     = {10.1090/S0002-9939-00-05513-1}
}

@article{ChenIbrahimKim2008,
  author  = {Chen, Ming-Hui and Ibrahim, Joseph G. and Kim, Sungduk},
  title   = {Properties and Implementation of {J}effreys's Prior in Binomial Regression Models},
  journal = {Journal of the American Statistical Association},
  volume  = {103},
  number  = {484},
  pages   = {1659--1664},
  year    = {2008},
  doi     = {10.1198/016214508000000779}
}

@article{SpeckmanLeeSun2009,
  author  = {Speckman, Paul L. and Lee, Jaeyong and Sun, Dongchu},
  title   = {Existence of the {MLE} and Propriety of Posteriors for a General Multinomial Choice Model},
  journal = {Statistica Sinica},
  volume  = {19},
  number  = {2},
  pages   = {731--748},
  year    = {2009}
}

@article{FernandezSteel1999,
  author  = {Fern{\'a}ndez, Carmen and Steel, Mark F. J.},
  title   = {Multivariate {S}tudent-$t$ Regression Models: Pitfalls and Inference},
  journal = {Biometrika},
  volume  = {86},
  number  = {1},
  pages   = {153--167},
  year    = {1999},
  doi     = {10.1093/biomet/86.1.153}
}

@article{FernandezSteel2000,
  author  = {Fern{\'a}ndez, Carmen and Steel, Mark F. J.},
  title   = {{B}ayesian Regression Analysis with Scale Mixtures of Normals},
  journal = {Econometric Theory},
  volume  = {16},
  number  = {1},
  pages   = {80--101},
  year    = {2000},
  doi     = {10.1017/S0266466600161043}
}

@article{CarvalhoPolsonScott2010,
  author  = {Carvalho, Carlos M. and Polson, Nicholas G. and Scott, James G.},
  title   = {The Horseshoe Estimator for Sparse Signals},
  journal = {Biometrika},
  volume  = {97},
  number  = {2},
  pages   = {465--480},
  year    = {2010},
  doi     = {10.1093/biomet/asq017}
}

@article{PolsonScott2012,
  author  = {Polson, Nicholas G. and Scott, James G.},
  title   = {On the Half-{C}auchy Prior for a Global Scale Parameter},
  journal = {Bayesian Analysis},
  volume  = {7},
  number  = {4},
  pages   = {887--902},
  year    = {2012},
  doi     = {10.1214/12-BA730}
}

@article{Jones2004,
  author  = {Jones, Galin L.},
  title   = {On the {M}arkov Chain Central Limit Theorem},
  journal = {Probability Surveys},
  volume  = {1},
  pages   = {299--320},
  year    = {2004},
  doi     = {10.1214/154957804100000051}
}

@article{Vehtari2021,
  author  = {Vehtari, Aki and Gelman, Andrew and Simpson, Daniel and Carpenter, Bob and B{\"u}rkner, Paul-Christian},
  title   = {Rank-Normalization, Folding, and Localization: An Improved {$\widehat{R}$} for Assessing Convergence of {MCMC} (with Discussion)},
  journal = {Bayesian Analysis},
  volume  = {16},
  number  = {2},
  pages   = {667--718},
  year    = {2021},
  doi     = {10.1214/20-BA1221}
}

@article{GineGotzeMason1997,
  author  = {Gin{\'e}, Evarist and G{\"o}tze, Friedrich and Mason, David M.},
  title   = {When Is the {S}tudent $t$-Statistic Asymptotically Standard Normal?},
  journal = {The Annals of Probability},
  volume  = {25},
  number  = {3},
  pages   = {1514--1531},
  year    = {1997},
  doi     = {10.1214/aop/1024404523}
}

@book{Feller1971,
  author    = {Feller, William},
  title     = {An Introduction to Probability Theory and Its Applications},
  volume    = {II},
  edition   = {Second},
  publisher = {Wiley},
  address   = {New York},
  year      = {1971}
}

@article{Weinberg1960,
  author  = {Weinberg, Steven},
  title   = {High-Energy Behavior in Quantum Field Theory},
  journal = {Physical Review},
  volume  = {118},
  number  = {3},
  pages   = {838--849},
  year    = {1960},
  doi     = {10.1103/PhysRev.118.838}
}

@article{Hepp1966,
  author  = {Hepp, Klaus},
  title   = {Proof of the {B}ogoliubov--{P}arasiuk Theorem on Renormalization},
  journal = {Communications in Mathematical Physics},
  volume  = {2},
  number  = {1},
  pages   = {301--326},
  year    = {1966},
  doi     = {10.1007/BF01773358}
}

@article{HahnZimmermann1968,
  author  = {Hahn, Yukap and Zimmermann, Wolfhart},
  title   = {An Elementary Proof of {D}yson's Power Counting Theorem},
  journal = {Communications in Mathematical Physics},
  volume  = {10},
  number  = {4},
  pages   = {330--342},
  year    = {1968},
  doi     = {10.1007/BF03399506}
}

@incollection{TerrinTaqqu1991,
  author    = {Terrin, Norma and Taqqu, Murad S.},
  title     = {Power Counting Theorem in {E}uclidean Space},
  booktitle = {Random Walks, {B}rownian Motion, and Interacting Particle Systems},
  editor    = {Durrett, Rick and Kesten, Harry},
  series    = {Progress in Probability},
  volume    = {28},
  publisher = {Birkh{\"a}user},
  address   = {Boston},
  pages     = {425--440},
  year      = {1991},
  doi       = {10.1007/978-1-4612-0459-6_24}
}

@article{NilssonPassare2013,
  author  = {Nilsson, Lisa and Passare, Mikael},
  title   = {{M}ellin Transforms of Multivariate Rational Functions},
  journal = {Journal of Geometric Analysis},
  volume  = {23},
  number  = {1},
  pages   = {24--46},
  year    = {2013},
  doi     = {10.1007/s12220-011-9235-7}
}

@article{BerkeschForsgardPassare2014,
  author  = {Berkesch, Christine and Forsg{\aa}rd, Jens and Passare, Mikael},
  title   = {{E}uler--{M}ellin Integrals and {$A$}-Hypergeometric Functions},
  journal = {Michigan Mathematical Journal},
  volume  = {63},
  number  = {1},
  pages   = {101--123},
  year    = {2014},
  doi     = {10.1307/mmj/1395234361}
}

@article{MatsubaraHeoMizeraTelen2023,
  author  = {Matsubara-Heo, Saiei-Jaeyeong and Mizera, Sebastian and Telen, Simon},
  title   = {Four Lectures on {E}uler Integrals},
  journal = {SciPost Physics Lecture Notes},
  volume  = {75},
  year    = {2023},
  doi     = {10.21468/SciPostPhysLectNotes.75}
}

@article{Panzer2023,
  author  = {Panzer, Erik},
  title   = {{H}epp's Bound for {F}eynman Graphs and Matroids},
  journal = {Annales de l'Institut Henri Poincar{\'e} D, Combinatorics, Physics and their Interactions},
  volume  = {10},
  number  = {1},
  pages   = {31--119},
  year    = {2023},
  doi     = {10.4171/AIHPD/126}
}

@article{Borinsky2023,
  author  = {Borinsky, Michael},
  title   = {Tropical {M}onte {C}arlo Quadrature for {F}eynman Integrals},
  journal = {Annales de l'Institut Henri Poincar{\'e} D, Combinatorics, Physics and their Interactions},
  volume  = {10},
  number  = {4},
  pages   = {635--685},
  year    = {2023},
  doi     = {10.4171/AIHPD/158}
}

@book{ArnoldGuseinZadeVarchenko1988,
  author    = {Arnold, V. I. and Gusein-Zade, S. M. and Varchenko, A. N.},
  title     = {Singularities of Differentiable Maps, Volume {II}: Monodromy and Asymptotics of Integrals},
  series    = {Monographs in Mathematics},
  volume    = {83},
  publisher = {Birkh{\"a}user},
  address   = {Boston},
  year      = {1988},
  doi       = {10.1007/978-1-4612-3940-6}
}

@book{DeLoeraRambauSantos2010,
  author    = {De Loera, Jes{\'u}s A. and Rambau, J{\"o}rg and Santos, Francisco},
  title     = {Triangulations: Structures for Algorithms and Applications},
  series    = {Algorithms and Computation in Mathematics},
  volume    = {25},
  publisher = {Springer},
  address   = {Berlin},
  year      = {2010},
  doi       = {10.1007/978-3-642-12971-1}
}

@book{Ziegler1995,
  author    = {Ziegler, G{\"u}nter M.},
  title     = {Lectures on Polytopes},
  series    = {Graduate Texts in Mathematics},
  volume    = {152},
  publisher = {Springer},
  address   = {New York},
  year      = {1995},
  doi       = {10.1007/978-1-4613-8431-1}
}

@book{Schrijver1986,
  author    = {Schrijver, Alexander},
  title     = {Theory of Linear and Integer Programming},
  publisher = {Wiley},
  address   = {Chichester},
  year      = {1986}
}

@article{KurganEtAl2001,
  author  = {Kurgan, Lukasz A. and Cios, Krzysztof J. and Tadeusiewicz, Ryszard and Ogiela, Marek and Goodenday, Lucy S.},
  title   = {Knowledge discovery approach to automated cardiac {SPECT} diagnosis},
  journal = {Artificial Intelligence in Medicine},
  year    = {2001},
  volume  = {23},
  number  = {2},
  pages   = {149--169},
  doi     = {10.1016/S0933-3657(01)00082-3}
}

@misc{SPECTdata,
  author       = {Cios, Krzysztof J. and Kurgan, Lukasz A. and Goodenday, Lucy S.},
  title        = {{SPECT} Heart},
  year         = {2001},
  howpublished = {UCI Machine Learning Repository},
  doi          = {10.24432/C5P304}
}

\end{document}